\let\SIAMoriginallabel\label
\let\SIAMoriginalrefstepcounter\refstepcounter
\AddToHook{package/hyperref/before}{%
  \let\label\SIAMoriginallabel
  \let\refstepcounter\SIAMoriginalrefstepcounter
}
\documentclass[final,onefignum,onetabnum]{siamart220329}
\usepackage{amsmath,amssymb,mathtools,booktabs}
\usepackage{microtype}
\usepackage{tikz}
\usetikzlibrary{arrows.meta}
\newsiamremark{remark}{Remark}
\newsiamremark{example}{Example}
\crefname{theorem}{Theorem}{Theorems}
\Crefname{theorem}{Theorem}{Theorems}
\crefname{lemma}{Lemma}{Lemmas}
\Crefname{lemma}{Lemma}{Lemmas}
\crefname{corollary}{Corollary}{Corollaries}
\Crefname{corollary}{Corollary}{Corollaries}
\crefname{proposition}{Proposition}{Propositions}
\Crefname{proposition}{Proposition}{Propositions}
\crefname{definition}{Definition}{Definitions}
\Crefname{definition}{Definition}{Definitions}
\crefname{remark}{Remark}{Remarks}
\Crefname{remark}{Remark}{Remarks}
\crefname{example}{Example}{Examples}
\Crefname{example}{Example}{Examples}
\newcommand{\R}{\mathbb R}
\newcommand{\Ssym}{\mathbb S}
\newcommand{\A}{\mathcal A}
\newcommand{\Xs}{\mathcal X_\star}
\newcommand{\Ys}{\mathcal Y_\star}
\newcommand{\ip}[2]{\langle #1,#2\rangle}
\newcommand{\norm}[1]{\left\|#1\right\|}
\newcommand{\fnorm}[1]{\left\|#1\right\|_F}
\newcommand{\tr}{\operatorname{tr}}
\newcommand{\rank}{\operatorname{rank}}
\newcommand{\range}{\operatorname{Range}}
\newcommand{\dist}{\operatorname{dist}}

\newcommand{\diag}{\operatorname{diag}}
\newcommand{\Span}{\operatorname{span}}
\newcommand{\Vsp}{\mathcal V_{\mathrm P}}
\newcommand{\Nsp}{\mathcal N_{\mathrm D}}
\newcommand{\Msp}{\mathcal U}
\newcommand{\Esp}{\mathcal E}

\headers{Growth of overparameterized semidefinite programs}{Lijun Ding}
\title{Growth and Error Bounds for Overparameterized Burer--Monteiro Formulations of Semidefinite Programs}
\author{Lijun Ding\thanks{Department of Mathematics, University of California San Diego, La Jolla, CA 92093, USA (\email{l2ding@ucsd.edu}).}}
\date{November 2026}
\hypersetup{
  pdftitle={Growth and Error Bounds for Overparameterized Burer--Monteiro Formulations of Semidefinite Programs},
  pdfauthor={Lijun Ding},
  pdfkeywords={semidefinite programming, Burer--Monteiro, singularity degree, strict complementarity, error bounds}
}
\begin{document}
\maketitle
\begin{abstract} The popular and scalable Burer--Monteiro approach to semidefinite programming (SDP) replaces the positive semidefinite variable $X \in \mathbb{R}^{n\times n}$ by the product $YY^\top$ with $Y\in \mathbb{R}^{n\times p}$. 
This approach often uses overparameterization: the width $p$ exceeds the rank of any optimal solution. Overparameterization is practical because the exact solution rank is typically unknown, but an upper bound is usually available. However, recent work on overparameterization in related problems shows that it can lead to higher-order growth and slow algorithmic convergence. In this paper, we characterize when the semidefinite program's regularity prevents this loss of growth. In particular, strict complementarity preserves quadratic growth of the overparameterized Burer--Monteiro formulation near a maximum-rank solution; the converse holds under the usual linear independence constraint qualification (LICQ). Our analysis relies on the augmented Lagrangian at a maximum-rank optimal dual slack. Its growth provides an error bound for the overparameterized formulation and is quadratic if and only if strict complementarity holds. 
We further determine higher-order growth of the overparameterized formulation using singularity degree, a classical measure of SDP difficulty. In particular, under LICQ, we show that sharp quartic growth of the overparameterized formulation is equivalent to the degree being equal to two when the factor width $p$ is large enough. 
%We provide examples showing the limits of the resu
%At a maximum-rank primal optimum, the augmented Lagrangian evaluated at a maximum-rank optimal dual slack has local quadratic growth if and only if strict complementarity holds, provided the factor width exceeds the maximum optimal primal rank. No constraint qualification or uniqueness assumption is needed. 
%More generally, if the optimal system has singularity degree $d\geq1$, facial reduction yields a factor-space error bound with exponent $2^{-d}$, including for infeasible factors. Degree two gives sharp quartic growth. Conversely, quartic growth implies degree at most two when the factor width is at least the dimension of the optimal slack kernel minus one. Under LICQ, the quadratic and quartic characterizations also hold for the feasible objective. 
%Explicit examples show that this width requirement cannot be replaced by mere overparameterization, and that the guaranteed exponent need not be sharp at higher degrees.
\end{abstract}

\section{Introduction}\label{sec:introduction}
Let $\Ssym^n$ denote the space of real symmetric $n\times n$ matrices. For a cost matrix $C\in\Ssym^n$, a right-hand-side vector $b\in\R^m$, and a linear map $\A:\Ssym^n\to\R^m$, consider the semidefinite program
\begin{equation}\tag{P}\label{prob:primal}
 p^\star:=\min_{X\in\Ssym^n}\ \ip{C}{X}
 \quad\text{subject to}\quad \A(X)=b,\quad X\succeq0.
\end{equation}
Here $X\succeq0$ means that $X$ is positive semidefinite (PSD), that is, $v^\top Xv\geq0$ for every $v\in\R^n$, and $\ip{C}{X}:=\tr(CX)$ is the trace inner product on $\Ssym^n$.\footnote{The trace of a square matrix $M\in\R^{n\times n}$ is the sum of its diagonal entries: $\tr(M)=\sum_{i=1}^n M_{ii}$.} Equipping $\Ssym^n$ with this inner product and $\R^m$ with the usual dot product defines the adjoint $\A^*:\R^m\to\Ssym^n$.
%by $\ip{\A^*y}{X}=y^\top\A(X)$ for all $y\in\R^m$ and $X\in\Ssym^n$. 
The dual of \eqref{prob:primal} is
\begin{equation}\tag{D}\label{prob:dual}
 d^\star:=\max_{y\in\R^m}\ b^\top y
 \quad\text{subject to}\quad Z(y):=C-\A^*y\succeq0.
\end{equation}
Throughout, we assume that both \eqref{prob:primal} and \eqref{prob:dual} attain their finite optimal values and that $p^\star=d^\star$. %; see \cref{def:duality}. 
We write $\Xs$ for the primal optimal set and $r$ for the \emph{maximum rank} of a matrix in $\Xs$.

Semidefinite programming models a wide range of applications in science and engineering \cite{GoemansWilliamson1995,BoydElGhaouiFeronBalakrishnan1994,CandesStrohmerVoroninski2013}.
%such as combinatorial optimization \cite{GoemansWilliamson1995}
%, system and control theory \cite{BoydElGhaouiFeronBalakrishnan1994}
%, and signal recovery \cite{CandesStrohmerVoroninski2013}. 
Classical methods include interior-point algorithms \cite{Alizadeh1995,HelmbergRendlVanderbeiWolkowicz1996} and operator-splitting methods \cite{WenGoldfarbYin2010,ODonoghueChuParikhBoyd2016}. 
However, these methods face scalability issues at large matrix dimensions: dense matrix storage requires order $n^2$ memory, standard cone projections use full eigenvalue decompositions, and interior-point iterations assemble and solve large linear systems \cite{VandenbergheBoyd1996}.

A key structure that enables more scalable methods \cite{YurtseverTroppFercoqUdellCevher2021,BurerMonteiro2003,BurerMonteiro2005} is the existence of low-rank optimal solutions: the Barvinok--Pataki bound gives rank $O(\sqrt n)$ when $m=O(n)$ \cite{Barvinok1995,Pataki1998}, and even the maximum optimal rank $r$ can be much smaller in structured applications \cite{CandesStrohmerVoroninski2013,CandesTao2010,DingUdell2021}.
In particular, the Burer--Monteiro formulation \cite{BurerMonteiro2003,BurerMonteiro2005} uses this low-rank structure 
%to address the scalability issue 
by parametrizing $X=YY^\top$ with $Y\in\R^{n\times p}$:
\begin{equation}\tag{BM-P}\label{prob:bm}
 \min_{Y\in\R^{n\times p}}\ f(Y):=\ip{C}{YY^\top}
 \quad\text{subject to}\quad g(Y):=\A(YY^\top)-b=0.
\end{equation}
Indeed, for a small factor width $p\geq r$, \eqref{prob:bm} has the same optimal value and corresponding global optimizers as \eqref{prob:primal} under $X=YY^\top$, while using only $np$ variables instead of $n(n+1)/2$, enabling scalable methods \cite{TangToh2024,BaiDuchiMei2019,MonteiroSujananiCifuentes2026,DingLuYang2025}. However, \eqref{prob:bm} is nonconvex in general.

\subsection{Overparameterization}\label{sec:overparameterization}
Overparameterization, meaning $p>r$, is common in practice \cite{BurerMonteiro2005,RosenCarloneBandeiraLeonard2019} and brings at least three benefits. First, flexibility in choosing the width: a conservative rank budget or adaptive increases accommodate the unknown optimal rank \cite{BurerMonteiro2005,BoumalVoroninskiBandeira2020}. Second, a benign optimization landscape: when the feasible region of \eqref{prob:bm} is a smooth manifold, sufficiently large widths make every second-order critical point globally optimal under standard assumptions \cite{BoumalVoroninskiBandeira2020,McRaeBoumal2024,McRaeAbdallaBandeiraBoumal2025}. Third, strong \emph{empirical} performance on many SDPs with low-rank solutions, using feasible, penalty, and augmented-Lagrangian methods \cite{TangToh2024,RosenCarloneBandeiraLeonard2019,BaiDuchiMei2019,MonteiroSujananiCifuentes2026,DingLuYang2025,BhojanapalliBoumalJainNetrapalli2018}.

However, additional factor columns can degrade objective growth. For example, for $X_\star\succeq0$ of rank $r<\min\{n,p\}$, the least-squares loss $\ell(F):=\fnorm{FF^\top-X_\star}^2$, with $F\in\R^{n\times p}$, has a local \emph{quartic} growth bound \cite[Lemma 4.4]{BaiDuchiMei2019}:
\begin{equation}\label{eq:toy}
 \ell(F)\geq c\,\dist(F,\mathcal F_\star)^4,
 \qquad \mathcal F_\star:=\{G\in\R^{n\times p}:GG^\top=X_\star\},
\end{equation}
where $c>0$ and the exponent four is sharp. This degraded growth can lead to slow convergence of gradient methods \cite{XiongDingDu2024,ZhuoKwonHoCaramanis2024}.
%; similar growth degeneration occurs in augmented-Lagrangian subproblems \cite[Proposition 5]{DingLuYang2025}. 
The strong empirical performance of methods based on overparameterized \eqref{prob:bm} contrasts with this slowdown, leading to the question:
\begin{center}
\itshape Does regularity of \eqref{prob:primal} enable fast convergence of optimization methods for \eqref{prob:bm}, despite the growth degeneration caused by overparameterization?
\end{center}

\subsection{Our approach: error bounds, augmented Lagrangian, strict complementarity, and singularity degree}\label{sec:approach}
Instead of studying specific methods, we study fundamental local error bounds for \eqref{prob:bm}: $\dist(Y,\Ys)\leq K R(Y)^\theta$,\footnote{Constants $c$, $C$, and $K$, including subscripted or primed variants, are positive unless defined otherwise. Their values may vary between bounds.}
%; positivity is not restated.} 
which convert a residual\footnote{A residual is a nonnegative measure of violation of conditions for optimality. It is zero if and only if the input is an optimal solution.} $R(Y)$ into the distance to $\Ys=\{Y:YY^\top\in\Xs\}$. We focus on error bounds because they describe conditioning and guide convergence analysis \cite{DingUdell2023,DrusvyatskiyLewis2018}. In particular, for objective-gap residuals, $\theta=1/2$ means quadratic growth, enabling fast local convergence of many first- and second-order methods under standard assumptions \cite{BaiDuchiMei2019,RebjockBoumal2025}. A natural residual is $R_{\mathrm P}(Y):=|f(Y)-p^\star|+\norm{g(Y)}$.

Instead of directly analyzing $R_{\mathrm P}$, we use the augmented-Lagrangian objective gap at an optimal multiplier. For $\rho>0$, define the augmented Lagrangian and our main residual by
\begin{align}
 \mathcal L_\rho(Y,y)
 &:=f(Y)-y^\top g(Y)+\frac{\rho}{2}\norm{g(Y)}^2,\label{eq:AL-intro} \;\text{and}\\
 %\notag
 %\\
% &=f(Y)-y^\top\bigl(\A(YY^\top)-b\bigr)
%      +\frac{\rho}{2}\norm{\A(YY^\top)-b}^2,\label{eq:AL-intro}\displaybreak[1]\\[.5ex]
 \Phi_\rho(Y)&:=\mathcal L_\rho(Y,y^\star)-p^\star,
\label{eq:Phi-intro}
\end{align}
where $y^\star$ is an optimal multiplier whose slack $Z^\star=C-\A^*y^\star$ has maximum rank among optimal dual slacks.  
We use the augmented-Lagrangian objective gap $\Phi_\rho$ for three reasons: (i) it is a valid residual: by \cref{prop:residual}, $\Phi_\rho\geq0$ always and its minimizers are exactly $\Ys$; (ii) by \cref{prop:residual} again, the local inequality $\Phi_\rho(Y)\leq K_1R_{\mathrm P}(Y)$ 
%in \cref{prop:residual} 
transfers any growth of $\Phi_\rho$ to $R_{\mathrm P}$ with the same exponent; and (iii) its connection to augmented-Lagrangian methods: the identity $\Phi_\rho(Y)=f(Y)-p^\star$ on feasible factors means that the growth of $\Phi_\rho$ can inform feasible methods and augmented-Lagrangian subproblems \cite{TangToh2024,CuiSunToh2019,LiaoDingZheng2024,DingLuYang2025}.

Strict complementarity\footnote{Strict complementarity means that an optimal primal-dual pair $(X,Z)$ satisfies $\rank X+\rank Z=n$; see \cref{def:sc}.} is a key SDP regularity condition that holds generically and in many structured applications \cite{AlizadehHaeberlyOverton1997,DingUdell2021,GarberKaplan2025}. To further measure the regularity and hardness of SDP, we use the singularity degree $d\in\{0,\ldots,n\}$ of the optimal system (\cref{def:sd}), with $d\leq1$ corresponding to strict complementarity. To see why singularity degree measures hardness, recall Sturm's matrix-space error bound \cite{Sturm2000,SremacWoerdemanWolkowicz2021} for $X\succeq0$ near an optimum:
\begin{equation}\label{eq:Sturm-intro}
 \dist(X,\Xs)\leq K R_{\mathrm P}(X)^{1/2^d}
 =K\bigl(|\ip C X-p^\star|+\norm{\A(X)-b}\bigr)^{1/2^d}.
\end{equation}
Larger $d$ gives weaker guaranteed growth and error bounds: a tiny residual can accompany poor solution accuracy, and methods may converge slowly.

\subsection{Our contributions}\label{sec:contributions}
Our contributions are fourfold.
\begin{enumerate}
\item \emph{Strict complementarity characterizes quadratic growth.} Our first main theorem, \cref{thm:quadratic}, proves that, for $p>r$, strict complementarity is equivalent to quadratic growth of $\Phi_\rho$ at a maximum-rank optimal factor. Because strict complementarity holds in the many settings described above, many SDPs retain quadratic growth despite overparameterization. Since quadratic growth enables fast local convergence of many methods under standard assumptions \cite{RebjockBoumal2025,BaiDuchiMei2019}, this characterization explains the strong empirical performance of many methods based on \eqref{prob:bm} \cite{Boumal2015Staircase,TangToh2024,DingLuYang2025}.
\item \emph{Singularity degree controls higher-order growth.} Our second main theorem, \cref{thm:general}, gives $\dist(Y,\Ys)\leq K\Phi_\rho(Y)^{1/2^d}\leq K'R_{\mathrm P}(Y)^{1/2^d}$ for $d\geq1$ and all $Y$ near a maximum-rank optimal factor $\bar Y$. Surprisingly, this preserves the matrix-space exponent in \eqref{eq:Sturm-intro} despite the degeneration in \eqref{eq:toy}; a generic matrix-to-factor lifting loses another square root. Our third main theorem, \cref{thm:quartic-converse}, gives sharp quartic growth for $d=2$ and $p>r$, and makes quartic growth equivalent to $d\leq2$ when $p\geq\dim\ker Z^\star-1$. Given recent fast methods for quartic-growth functions \cite{DavisDrusvyatskiyJiang2025}, we expect fast methods for degenerate SDPs with singularity degree two.
\item \emph{Limits of the main theorems.} \Cref{ex:family} shows that the growth bound in \cref{thm:general} need not be sharp. \Cref{ex:five} has degree three but sharp quartic growth at $p=2$ and eighth-order growth at $p\geq3$. Since $\dim\ker Z^\star=4$, it supports the sharp factor-width requirement in \cref{thm:quartic-converse}.
\item \emph{Further equivalences under a constraint qualification.} Under the linear independence constraint qualification (LICQ) for \eqref{prob:bm} (\cref{def:licq}), \cref{thm:quadratic} makes quadratic growth of the feasible objective $f-p^\star$ equivalent to strict complementarity when $p>r$. Under the same width condition as above, \cref{thm:quartic-converse} makes quartic growth of that objective equivalent to $d\leq2$.
\end{enumerate}

\begin{figure}[!t]
\centering
\begin{tikzpicture}[
 panel/.style={draw=black!55,rounded corners=4pt,line width=.6pt},
 item/.style={draw=black!45,rounded corners=3pt,fill=black!2,
  text width=3.4cm,minimum height=1.12cm,align=center,inner sep=4pt,font=\footnotesize},
 link/.style={line width=.65pt},
 title/.style={font=\small\bfseries,align=center},
 assumption/.style={font=\footnotesize,align=center},
 result/.style={font=\small,align=center}
]
% Three results in one row; the general bound occupies the middle panel.
\foreach \x in {0,4.35,8.7}{\draw[panel] (\x,0) rectangle +(4.1,6.8);}
\node[title] at (2.05,6.4) {Quadratic growth};
\node[assumption] at (2.05,5.85) {$p>r$};
\node[item] (qsc) at (2.05,4.9)
 {Strict complementarity\\[3pt]$r+\rank Z^\star=n$};
\node[item] (qal) at (2.05,3.1)
 {Augmented Lagrangian\\[3pt]$\Phi_\rho(Y)\geq c\,\dist(Y,\Ys)^2$};
\node[item] (qfeas) at (2.05,1.3)
 {Feasible objective\\[3pt]$f(Y)-p^\star\geq c\,\dist(Y,\Ys)^2$\\[-1pt]$g(Y)=0$};
\draw[link,{Latex}-{Latex}] (qsc.south) -- (qal.north);
\draw[link,{Latex}-{Latex}] (qal.south) -- node[right=3pt,font=\scriptsize] {LICQ} (qfeas.north);
\node[result] at (2.05,-.4) {\Cref{thm:quadratic}};

\node[title] at (6.4,6.4) {General growth};
\node[assumption] at (6.4,5.85) {$p\geq r$};
\node[item] (degree) at (6.4,4.9)
 {Singularity degree\\[3pt]$d\in\{1,\ldots,n\}$};
\node[item] (gal) at (6.4,3.2)
 {Augmented Lagrangian\\[3pt]
 $\dist(Y,\Ys)\leq K\Phi_\rho(Y)^{1/2^d}$};
\node[item] (gpr) at (6.4,1.1)
 {Natural primal error bound\\[3pt]$\dist(Y,\Ys)\leq K'R_{\mathrm P}(Y)^{1/2^d}$};
\draw[link,-{Latex}] (degree.south) -- (gal.north);
\draw[link,-{Latex}] (gal.south) -- (gpr.north);
\node[result] at (6.4,-.4) {\Cref{thm:general}};

\node[title] at (10.75,6.4) {Quartic growth};
\node[assumption,font=\scriptsize] at (10.75,5.85)
 {$p\geq\max\{{r+1},\dim\ker Z^\star-1\}$};
\node[item] (fsd) at (10.75,4.9)
 {Singularity degree\\[3pt]$d\leq2$};
\node[item] (fal) at (10.75,3.1)
 {Augmented Lagrangian\\[3pt]$\Phi_\rho(Y)\geq c\,\dist(Y,\Ys)^4$};
\node[item] (ffeas) at (10.75,1.3)
 {Feasible objective\\[3pt]$f(Y)-p^\star\geq c\,\dist(Y,\Ys)^4$\\[-1pt]$g(Y)=0$};
\draw[link,{Latex}-{Latex}] (fsd.south) -- (fal.north);
\draw[link,{Latex}-{Latex}] (fal.south) -- node[right=3pt,font=\scriptsize] {LICQ} (ffeas.north);
\node[result] at (10.75,-.4) {\Cref{thm:quartic-converse}};
\end{tikzpicture}
\caption{Summary of the main results under attained strong duality. Here $\bar Y$ and $y^\star$ solve \eqref{prob:bm} and \eqref{prob:dual}, respectively; $r=\rank(\bar Y\bar Y^\top)$ is the maximum primal optimal rank, and $Z^\star=C-\A^*y^\star$ has maximum optimal slack rank. The residuals are $\Phi_\rho(Y)=\mathcal L_\rho(Y,y^\star)-p^\star$ and $R_{\mathrm P}(Y)=|f(Y)-p^\star|+\norm{g(Y)}$. All bounds are local at $\bar Y$. The equivalences involving the feasible objective require LICQ (\cref{def:licq}).}
\label{fig:overview}
\end{figure}
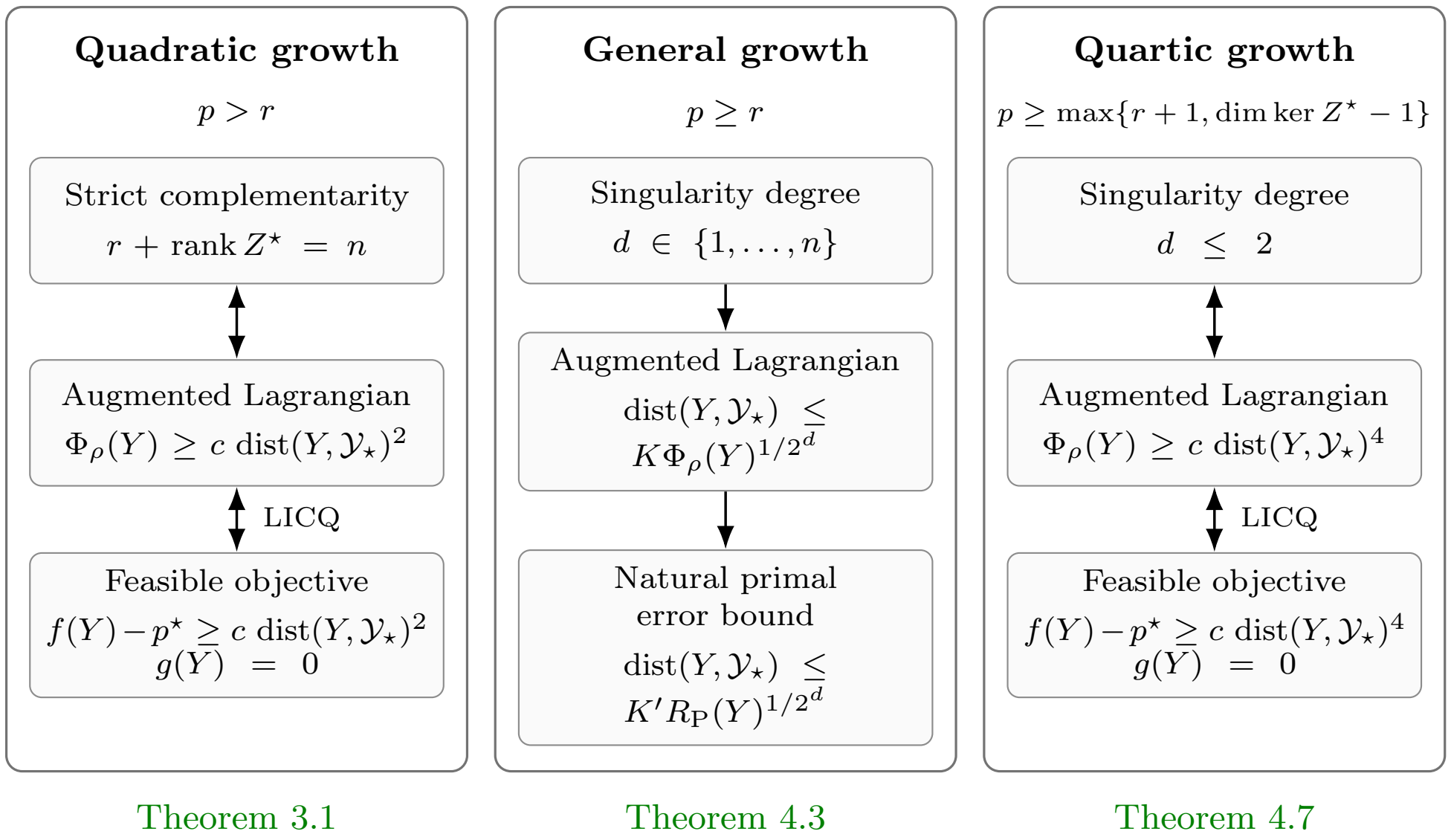

\noindent\textbf{Paper organization.} \Cref{sec:preliminaries} introduces optimal solution geometry, residual comparisons, and a linear error bound. \Cref{sec:quadratic} characterizes quadratic growth through strict complementarity. \Cref{sec:higher} proves the general and quartic growth bounds and gives examples showing their limits. \Cref{sec:conclusion} summarizes the results. \Cref{lem:hessian-rank} verifies the additional Hessian-rank condition for the adaptive-gradient application. \Cref{fig:overview} summarizes the main results.

\section{Preliminaries}\label{sec:preliminaries}
We first introduce basic notions and notation. We then describe two SDP regularity conditions: attained strong duality and strict complementarity. We conclude by establishing residual comparisons, a linear error bound, and growth transfer under LICQ. 
We defer facial reduction and singularity degree to \cref{sec:higher}.

We write $C^2$ for twice continuously differentiable functions and use smooth to mean infinitely differentiable. Following \cite[Chapter 3]{Boumal2023Manifolds} and \cite[Chapter 5]{Lee2013}, smooth manifolds here are submanifolds of the ambient Euclidean space with its induced topology. For $x$ on such a manifold $\mathcal M$, the tangent space $T_x\mathcal M$ consists of velocities $\gamma'(0)$ of smooth curves in $\mathcal M$ with $\gamma(0)=x$.

All vector norms are Euclidean and all matrix distances use the Frobenius norm. For a subspace $\Msp$ of a Euclidean space, $P_{\Msp}$ denotes the orthogonal projector onto $\Msp$. Constants in local bounds may depend on the fixed data, reference point, and $\rho$, but not on the nearby variable. For a PSD matrix $A$, $A^{1/2}$ denotes its unique PSD square root: if $A=Q\diag(\lambda_i)Q^\top$ is an eigendecomposition with $\lambda_i\geq0$, then $A^{1/2}=Q\diag(\sqrt{\lambda_i})Q^\top$. 

\subsection{SDP regularity conditions} Throughout the paper, we assume attained strong duality:

\begin{definition}[Attained strong duality]\label[definition]{def:duality}
We say that \eqref{prob:primal} and \eqref{prob:dual} have attained strong duality if both have optimal solutions and their finite optimal values satisfy $p^\star=d^\star$.
\end{definition}
We use $\Xs$ for the optimal matrix set and $\Ys$ for the optimal factor set:
\begin{equation}\label{eq:solution-sets}
 \Xs=\{X\succeq0:\A(X)=b,\ \ip{C}{X}=p^\star\},
 \qquad \Ys=\{Y\in\R^{n\times p}:YY^\top\in\Xs\}.
\end{equation}
Fix a maximum-rank $\bar X=\bar Y\bar Y^\top\in\Xs$ of rank $r$, with $p\geq r$, and a maximum-rank optimal slack $Z^\star=C-\A^*y^\star$. Define the primal range and dual kernel together by
\begin{equation}\label{eq:optimal-spaces}
 \Vsp:=\range\bar X,\qquad \Nsp:=\ker Z^\star.
\end{equation}
Attained strong duality gives complementarity:
\begin{equation}\label{eq:complementarity}
 \ip{Z^\star}{\bar X}
 \overset{(a)}{=}\ip{C}{\bar X}-(y^\star)^\top b
 =p^\star-d^\star=0
 \overset{Z^\star,\bar X\succeq0}{\Longrightarrow}
 Z^\star\bar X=0.
\end{equation}
Here $(a)$ uses $Z^\star=C-\A^*y^\star$, the adjoint identity, and $\A(\bar X)=b$. Consequently, $\Vsp\subseteq \Nsp$. The next lemma gives a range containing all primal optimal ranges and a kernel contained in all optimal dual kernels. These spaces will be useful for optimal factor geometry and error bounds.

\begin{lemma}[Maximum-rank primal and dual solutions]\label[lemma]{lem:maxrange}
Every $X\in\Xs$ has range contained in $\Vsp$. In particular, every $Y\in\Ys$ has columns in $\Vsp$. Moreover,
\begin{equation}\label{eq:optimal-supported}
 \Xs=\{X\succeq0:\range X\subseteq \Vsp,\ \A(X)=b\}.
\end{equation}
Every optimal dual slack $Z$ satisfies
\begin{equation}\label{eq:dual-optimal-range}
 \range Z\subseteq\range Z^\star,
 \qquad \Nsp=\ker Z^\star\subseteq\ker Z.
\end{equation}
\end{lemma}
\begin{proof}
For PSD matrices, $\ker(X+\bar X)=\ker X\cap\ker\bar X$. If $\range X$ were not contained in $\Vsp$, the optimal matrix $(X+\bar X)/2$ would have rank greater than $r$. This proves the primal range statement. Conversely, a feasible $X$ supported in $\Vsp$ satisfies $Z^\star X=0$, so $\ip{C}{X}=(y^\star)^\top b=p^\star$. Similarly, $(Z+Z^\star)/2$ is an optimal dual slack. If $\range Z$ were not contained in $\range Z^\star$, this average would have rank greater than $\rank Z^\star$, contradicting maximality. Taking orthogonal complements gives the kernel inclusion.
\end{proof}

Complementarity gives $\Vsp\subseteq \Nsp$, as shown in \eqref{eq:complementarity}. Strict complementarity strengthens this inclusion to equality, $\Vsp=\Nsp$, which is a regularity condition central to SDP conditioning and algorithms \cite{DingUdell2021,GarberKaplan2025}.
\begin{definition}[Strict complementarity]\label[definition]{def:sc}
The SDP satisfies strict complementarity if it has attained strong duality and an optimal primal-dual pair $(X,Z)$ with $\range X=\ker Z$. By complementarity and the rank-nullity theorem, the equality $\range X=\ker Z$ is equivalent to $\rank X+\rank Z=n$.
\end{definition}

\subsection{Growth, residuals, and a constraint qualification}\label{sec:residuals}
For $F:\R^{n\times p}\to[0,\infty)$ with zero set $\mathcal F_\star:=F^{-1}(0)$ and $\bar Y\in\mathcal F_\star$, a local $q$-power growth bound, $q>0$, means that constants $c,\varepsilon>0$ satisfy
\begin{equation}\label{eq:growth-definition}
 F(Y)\geq c\,\dist(Y,\mathcal F_\star)^q\qquad
 \text{if }\fnorm{Y-\bar Y}<\varepsilon.
\end{equation}
Larger powers give weaker local lower bounds.

Recall the augmented Lagrangian $\mathcal L_\rho$ and its objective gap $\Phi_\rho$ defined in \eqref{eq:AL-intro} and \eqref{eq:Phi-intro}. The next proposition shows that $\Phi_\rho$ measures optimality and compares its error bounds with those based on objective error and infeasibility.
\begin{proposition}[Optimality and primal objective-feasibility residual]\label[proposition]{prop:residual}
For every $\rho>0$, the augmented-Lagrangian residual decomposes as
\begin{equation}\label{eq:AL-decomposition}
 \Phi_\rho(Y)=\ip{Z^\star}{YY^\top}+\frac\rho2\norm{g(Y)}^2
 =\fnorm{(Z^\star)^{1/2}Y}^2+\frac\rho2\norm{g(Y)}^2.
\end{equation}
Thus $\Phi_\rho\geq0$, and $\Phi_\rho(Y)=0$ if and only if $Y\in\Ys$. If $g(Y)=0$, then $\Phi_\rho(Y)=f(Y)-p^\star$. Locally at $\bar Y$, $\Phi_\rho(Y)\leq K_1R_{\mathrm P}(Y)$ with $K_1=\max\{1,\norm{y^\star}+\rho/2\}$. Consequently, an error bound $\dist(Y,\Ys)\leq K\Phi_\rho(Y)^\theta$ implies $\dist(Y,\Ys)\leq KK_1^\theta R_{\mathrm P}(Y)^\theta$.
\end{proposition}
\begin{proof}
\NoEndMark
The augmented-Lagrangian definition, the adjoint, and attained strong duality give
\begin{equation}\label{eq:slack-residual-identity}
\begin{array}{r@{\;}c@{\;}l}
 \mathcal L_\rho(Y,y^\star)-p^\star
 &\overset{\eqref{eq:AL-intro}}{=}&
 f(Y)-(y^\star)^\top g(Y)-p^\star
       +\displaystyle\frac\rho2\norm{g(Y)}^2\\[1.2ex]
 &\overset{\eqref{prob:bm},\eqref{prob:dual},\ p^\star=d^\star}{=}&
 \ip{C-\A^*y^\star}{YY^\top}+\displaystyle\frac\rho2\norm{g(Y)}^2\\[1.2ex]
 &\overset{\eqref{prob:dual}}{=}&\ip{Z^\star}{YY^\top}+\displaystyle\frac\rho2\norm{g(Y)}^2 \\ [1.2ex]
 &\overset{(a)}{=} &\fnorm{(Z^\star)^{1/2}Y}^2+\displaystyle\frac\rho2\norm{g(Y)}^2,
\end{array}
\end{equation}
where $(a)$ uses trace cyclicity and $Z^\star=((Z^\star)^{1/2})^2$.
Hence, by the definition of $\Phi_\rho$ in \eqref{eq:Phi-intro}, the decomposition \eqref{eq:AL-decomposition} holds.
%%%
%\begin{equation}\label{eq:AL-decomposition-proof}
%\begin{array}{r@{\;}c@{\;}l}
% \Phi_\rho(Y)
% &\overset{\eqref{eq:Phi-intro}}{=}&
% \mathcal L_\rho(Y,y^\star)-p^\star\\[1.2ex]
% &\overset{\eqref{eq:slack-residual-identity}}{=}&
% \ip{Z^\star}{YY^\top}+\displaystyle\frac\rho2\norm{g(Y)}^2
% \;\overset{(a)}{=}\;\fnorm{(Z^\star)^{1/2}Y}^2+\displaystyle\frac\rho2\norm{g(Y)}^2,
%\end{array}
%\end{equation}
%where $(a)$ uses trace cyclicity and $Z^\star=((Z^\star)^{1/2})^2$. 
%%%
With \eqref{eq:AL-decomposition}, we immediately have $\Phi_\rho(Y)\geq0$, $\Phi_\rho(Y)=0\Longleftrightarrow Y\in\Ys$, and $\Phi_\rho(Y)=f(Y)-p^\star$ when $g(Y)=0$. In a neighborhood of $\bar Y$ where $\norm{g(Y)}\leq1$, the definition of $\Phi_\rho$ in \eqref{eq:Phi-intro} gives
\begin{equation}\label{eq:residual-comparison}
\begin{aligned}
 \Phi_\rho(Y)
 &\leq |f(Y)-p^\star|+(\norm{y^\star}+\rho/2)\norm{g(Y)}
 &\leq K_1R_{\mathrm P}(Y),
\end{aligned}
\end{equation}
where $K_1=\max\{1,\norm{y^\star}+\rho/2\}.$
Note that \eqref{eq:residual-comparison} turns the inequality $\dist(Y,\Ys)\leq K\Phi_\rho(Y)^\theta$ into $\dist(Y,\Ys)\leq KK_1^\theta R_{\mathrm P}(Y)^\theta$ with the same exponent.\nobreak\hfill\proofbox
\end{proof}

Next, we consider the linear independence constraint qualification for \eqref{prob:bm}. 
\begin{definition}[Linear independence constraint qualification]\label[definition]{def:licq}
The linear independence constraint qualification (LICQ) for \eqref{prob:bm} holds at a feasible factor $\bar Y$ if the constraint gradients $\nabla g_1(\bar Y),\ldots,\nabla g_m(\bar Y)$ are linearly independent. Equivalently, the differential $Dg(\bar Y):\R^{n\times p}\to\R^m$ is onto, where
\begin{equation}\label{eq:licq}
 Dg(\bar Y)[H]=\A(\bar YH^\top+H\bar Y^\top).
\end{equation}
\end{definition}
%For example, unit-row constraints $g_i(Y)=\norm{Y_{i:}}^2-1$ satisfy LICQ at every feasible factor: their gradients $\nabla g_i(Y)=2e_iY_{i:}$, $i=1,\ldots,n$, are supported on distinct rows and are nonzero since $\norm{Y_{i:}}=1$. Here $e_i$ is the $i$th coordinate vector.

A useful consequence of the differential of a map $h$ being onto is that we can measure the distance from a point to the zero set of $h$ in terms of the violation of the equation $h=0$.
\begin{lemma}[Linear error bound]\label[lemma]{lem:implicit-correction}
Let $E$ and $V$ be finite-dimensional Euclidean spaces, and let $h:E\to V$ be continuously differentiable near $\bar x$, with $h(\bar x)=0$. If $Dh(\bar x)$ is onto $V$, then there are $K,\varepsilon>0$ such that every $x$ with $\norm{x-\bar x}<\varepsilon$ admits a correction $\widehat x\in h^{-1}(0)$ satisfying
\begin{equation}\label{eq:implicit-correction}
 \dist(x,h^{-1}(0))\leq\norm{x-\widehat x}\leq K\norm{h(x)}.
\end{equation}
The corrections can be chosen continuously in $x$, with $\widehat x=\bar x$ when $x=\bar x$.
\end{lemma}
\begin{proof}
\NoEndMark
Set $\mathcal T=\ker Dh(\bar x)$, let $P_{\mathcal T}:E\to\mathcal T$ be its orthogonal projector, and define $\Psi:E\to\mathcal T\times V$ by $\Psi(x)=(P_{\mathcal T}(x-\bar x),h(x))$. Its differential at $\bar x$ is invertible: if $P_{\mathcal T}v=0$ and $Dh(\bar x)[v]=0$, then $v\in\mathcal T^\perp\cap\mathcal T=\{0\}$, and surjectivity of $Dh(\bar x)$ gives $\dim E=\dim\mathcal T+\dim V$. By the inverse function theorem, $\Psi$ has a continuously differentiable local inverse. For $x$ sufficiently close to $\bar x$, define $\widehat x=\Psi^{-1}(P_{\mathcal T}(x-\bar x),0)$. Then $h(\widehat x)=0$, and continuity of the inverse keeps $\widehat x$ near $\bar x$ when $x$ is near $\bar x$. Local Lipschitz continuity of $\Psi^{-1}$ yields $\norm{x-\widehat x}\leq K\norm{\Psi(x)-\Psi(\widehat x)}=K\norm{h(x)}$, proving \eqref{eq:implicit-correction}.\nobreak\hfill\proofbox
\end{proof}

Using the preceding lemma and LICQ, we can relate the quadratic or higher-order growth of the function $\Phi_\rho$ to the growth of the objective on feasible factors.

\begin{lemma}[Growth on feasible factors]\label[lemma]{lem:licq-transfer}
Suppose LICQ holds at $\bar Y\in\Ys$. For every $q\geq2$ and fixed $\rho>0$, a local bound
\begin{equation}\label{eq:AL-q-growth}
 \Phi_\rho(Y)\geq c_1\dist(Y,\Ys)^q
 \quad\text{for all }Y\text{ near }\bar Y
\end{equation}
with some $c_1>0$ is equivalent to the existence of $c>0$ such that
\begin{equation}\label{eq:feasible-q-growth}
 f(Y)-p^\star\geq c\,\dist(Y,\Ys)^q
 \quad\text{for feasible }Y\text{ near }\bar Y.
\end{equation}
\end{lemma}
\begin{proof}
\NoEndMark
By \cref{prop:residual}, for feasible factors the local bound \eqref{eq:AL-q-growth} reduces to \eqref{eq:feasible-q-growth}. For the converse, suppose \eqref{eq:feasible-q-growth} holds with $c>0$. Under LICQ, $Dg(\bar Y)$ is onto $\R^m$. Applying \cref{lem:implicit-correction} with $h=g$ therefore provides a nearby feasible correction $\widehat Y$ for every $Y$ near $\bar Y$, with
\begin{equation}\label{eq:licq-correction}
 \fnorm{\widehat Y-Y}\leq\kappa\norm{g(Y)}.
\end{equation}
By feasibility and attained strong duality,
\begin{equation}\label{eq:licq-gap-transfer}
\begin{aligned}
 f(\widehat Y)-p^\star
 &\;\overset{\eqref{prob:bm},\eqref{prob:dual}}{=}\;
 \ip{Z^\star+\A^*y^\star}{\widehat Y\widehat Y^\top}-(y^\star)^\top b\\
 &\;\overset{g(\widehat Y)=0}{=}\;
 \ip{Z^\star}{\widehat Y\widehat Y^\top}
 =\fnorm{(Z^\star)^{1/2}\widehat Y}^2\\
 &\leq2\fnorm{(Z^\star)^{1/2}Y}^2
       +2\norm{Z^\star}_{\mathrm{op}}\fnorm{\widehat Y-Y}^2\\
 &\;\overset{\eqref{eq:licq-correction}}{\leq}\;
 2\fnorm{(Z^\star)^{1/2}Y}^2
       +2\norm{Z^\star}_{\mathrm{op}}\kappa^2\norm{g(Y)}^2
 \;\overset{\eqref{eq:AL-decomposition}}{\leq}\;C_\rho\Phi_\rho(Y).
\end{aligned}
\end{equation}
Here $C_\rho:=2+\frac{4\norm{Z^\star}_{\mathrm{op}}\kappa^2}{\rho}$, and the last step uses the decomposition in \cref{prop:residual}; $\norm{Z^\star}_{\mathrm{op}}$ is the largest eigenvalue of $Z^\star$. Combining \eqref{eq:feasible-q-growth}, \eqref{eq:licq-correction}, and \eqref{eq:licq-gap-transfer} gives, for suitable $C,C'>0$,
\begin{gather}
 \dist(Y,\Ys)
 \leq\fnorm{Y-\widehat Y}+\dist(\widehat Y,\Ys)\label{eq:licq-distance-transfer}\\
 \leq\kappa\sqrt{2/\rho}\,\Phi_\rho(Y)^{1/2}
       +(C_\rho/c)^{1/q}\Phi_\rho(Y)^{1/q}
 =C\Phi_\rho(Y)^{1/2}+C'\Phi_\rho(Y)^{1/q}.\notag
\end{gather}
By continuity and $\Phi_\rho(\bar Y)=0$ from \cref{prop:residual}, we have $\Phi_\rho(Y)\leq1$ for $Y$ sufficiently close to $\bar Y$. Since $q\geq2$, \eqref{eq:licq-distance-transfer} then implies $\dist(Y,\Ys)\leq C''\Phi_\rho(Y)^{1/q}$ for $C''=C+C'$, proving the local growth bound \eqref{eq:AL-q-growth}.\nobreak\hfill\proofbox
\end{proof}

\section{Quadratic growth and strict complementarity}\label{sec:quadratic}
This section characterizes quadratic growth through strict complementarity. We first state the main result, then prove it by describing the local optimal factor manifold and analyzing the augmented-Lagrangian Hessian.
\begin{theorem}[Quadratic growth]\label[theorem]{thm:quadratic}
Consider \eqref{prob:primal} and suppose attained strong duality holds. Let $\bar X=\bar Y\bar Y^\top$ have maximum optimal rank $r$, and let $y^\star$ be an optimal solution of \eqref{prob:dual} whose slack $Z^\star=C-\A^*y^\star$ has maximum optimal dual rank. Fix $\rho>0$. If $p>r$, the following are equivalent:
\begin{enumerate}
\item \eqref{prob:primal} satisfies strict complementarity, or equivalently, the singularity degree $d$ defined in \cref{def:sd} satisfies $d\leq1$;
\item $\Phi_\rho$ has local quadratic growth at $\bar Y$.
\end{enumerate}
Moreover, statement 1 implies statement 2 also when $p=r$. If $p>r$ and LICQ holds at $\bar Y$, these statements are also equivalent to local quadratic growth of $f-p^\star$ on the feasible set of \eqref{prob:bm}: $f(Y)-p^\star\geq c\,\dist(Y,\Ys)^2$ for all feasible $Y$ near $\bar Y$.
\end{theorem}

\begin{remark}[Feasible growth and prior assumptions]\label[remark]{rem:BDM}
By \cref{prop:residual}, strict complementarity implies quadratic growth of $f-p^\star$ on feasible factors without assuming a smooth feasible manifold or a unique primal optimum, as required in \cite[Section 4.3.2]{BaiDuchiMei2019}, thereby allowing the method to be applied in a broader setting.
\end{remark}

The proof has three steps. First, the Morse--Bott characterization in \cref{lem:MB} says that quadratic growth of $\Phi_\rho$ is equivalent to $\Ys$ being a smooth manifold near $\bar Y$ and satisfying
\begin{equation}\label{eq:kernel-tangent-criterion}
 \ker\nabla^2\Phi_\rho(\bar Y)=T_{\bar Y}\Ys.
\end{equation}
Second, \cref{lem:manifold} establishes that $\Ys$ is a smooth manifold near $\bar Y$ and gives a concrete formula for $T_{\bar Y}\Ys$. Third, we use the Hessian quadratic form, described in \eqref{eq:AL-hessian}, to show that \eqref{eq:kernel-tangent-criterion} is equivalent to strict complementarity. The further equivalence for the feasible objective under LICQ follows from \cref{lem:licq-transfer}.
%, using $\Phi_\rho(Y)=f(Y)-p^\star$ when $g(Y)=0$ from \cref{prop:residual}.

\subsection{Geometric ingredients}\label{sec:solution-manifold}
We use the following Morse--Bott characterization of quadratic growth \cite[Proposition 2.3, Theorem 2.16, and Corollary 2.17]{RebjockBoumal2025}.
\begin{lemma}[Morse--Bott characterization]\label[lemma]{lem:MB}
Let $F:\R^N\to\R$ be smooth near $\bar z$, with $F(\bar z)=0$ and $F\geq0$ nearby. Then $F$ has local quadratic growth relative to its zero set $F^{-1}(0)$ at $\bar z$ if and only if $F^{-1}(0)$ is a smooth manifold $\mathcal M$ near $\bar z$ and
\begin{equation}\label{eq:MB-equivalence}
 \ker\nabla^2F(\bar z)=T_{\bar z}\mathcal M.
\end{equation}
\end{lemma}

Next, to characterize $T_{\bar Y}\Ys$, let $U\in\R^{n\times r}$ have orthonormal columns spanning $\Vsp$. Define the reduced constraint map by
\begin{equation}\label{eq:reduced-map}
 \A_{\Vsp}:\Ssym^r\to\R^m,
 \qquad \A_{\Vsp}(G):=\A(UGU^\top),
\end{equation}
and set $\bar B=U^\top\bar Y$. We have the following lemma for the reduced map and $T_{\bar Y}\Ys$.
\begin{lemma}[Local optimal geometry]\label[lemma]{lem:manifold}
\begin{enumerate}
\item For every full-row-rank $B\in\R^{r\times p}$ near $\bar B$, the differential of $B\mapsto\A_{\Vsp}(BB^\top)$ is onto $\range\A_{\Vsp}$ and is given by
\begin{equation}\label{eq:reduced-differential}
 \R^{r\times p}\ni D\longmapsto
 \A_{\Vsp}(BD^\top+DB^\top)\in\range\A_{\Vsp}.
\end{equation}
\item The set $\Ys$ is a smooth manifold near $\bar Y$, with tangent space
\begin{equation}\label{eq:tangent-solutions}
 T_{\bar Y}\Ys
 =\{H:\range H\subseteq\Vsp,\quad
 \A(\bar YH^\top+H\bar Y^\top)=0\}.
\end{equation}
\end{enumerate}
If $r=0$, the differential in part 1 is the zero map onto $\{0\}$, while $\Ys=\{0\}$ and its tangent space is $\{0\}$.
\end{lemma}
\begin{proof}
\NoEndMark
If $r=0$, \cref{lem:maxrange} gives $\Xs=\{0\}$ and $\Ys=\{0\}$, and both assertions are immediate. Suppose $r>0$.

For part 1, expansion of $(B+tD)(B+tD)^\top$ gives \eqref{eq:reduced-differential}. For any $G\in\Ssym^r$, the choice $D=\tfrac12G(BB^\top)^{-1}B$ satisfies $BD^\top+DB^\top=G$. Hence the differential maps onto $\range\A_{\Vsp}$.

For part 2, the optimal factors have the form $Y=UB$ with $\A_{\Vsp}(BB^\top)=b$. Near $\bar B$, every $B$ has full row rank. Part 1 therefore makes the differential have constant rank $\rank\A_{\Vsp}$. By the constant rank theorem and the tangent-space characterization \cite[Theorem 5.12 and Exercise 5.40]{Lee2013}, the level set $\{B\in\R^{r\times p}:\A_{\Vsp}(BB^\top)=b\}$ is a smooth manifold locally at $\bar B$, with tangent space
\begin{equation}\label{eq:reduced-tangent}
 \{D\in\R^{r\times p}:\A_{\Vsp}(\bar BD^\top+D\bar B^\top)=0\}.
\end{equation}
The linear isometry $B\mapsto UB$ identifies this local level set with $\Ys$ (using \cref{lem:maxrange} and \eqref{eq:reduced-map}) and sends $D$ to $UD$. Applying the isometry to \eqref{eq:reduced-tangent} gives \eqref{eq:tangent-solutions}.\nobreak\hfill\proofbox
\end{proof}

\subsection{Proof of the quadratic characterization}
\begin{proof}[Proof of \cref{thm:quadratic}]
At $\bar Y$, $Z^\star\bar Y=0$ and $g(\bar Y)=0$. Differentiating \eqref{eq:Phi-intro} yields
\begin{equation}\label{eq:AL-hessian}
 \ip{H}{\nabla^2\Phi_\rho(\bar Y)[H]}
 =2\fnorm{(Z^\star)^{1/2}H}^2
 +\rho\norm{\A(\bar YH^\top+H\bar Y^\top)}^2.
\end{equation}
Here the left side uses the Frobenius inner product on factors. If strict complementarity holds, $\ker Z^\star=\Vsp$. The kernel of \eqref{eq:AL-hessian} is then exactly \eqref{eq:tangent-solutions}. The local manifold lemma and \cref{lem:MB}, applied to the smooth function %the polynomial
$\Phi_\rho$, prove quadratic growth. This direction needs only $p\geq r$.

If strict complementarity fails, there is a nonzero $v\in\Nsp\cap\Vsp^\perp$ and, since $p>r$, a nonzero $a\in\ker\bar Y$. For $H=va^\top$, we have $Z^\star H=0$ and $\bar YH^\top+H\bar Y^\top=0$. By \eqref{eq:AL-hessian}, $H\in\ker\nabla^2\Phi_\rho(\bar Y)$. According to \eqref{eq:tangent-solutions}, $H\notin T_{\bar Y}\Ys$, since it has nonzero columns outside $\Vsp$. Thus \eqref{eq:kernel-tangent-criterion} fails, so \cref{lem:MB} rules out quadratic growth. Finally, \cref{prop:first-step} identifies strict complementarity with $d\leq1$.

Under LICQ, \cref{lem:licq-transfer} with $q=2$ gives the further equivalence with quadratic growth of the feasible objective.
\end{proof}

\section{Singularity degree and higher-order growth}\label{sec:higher}
In this section, we study higher-order growth by connecting it with singularity degree, as defined in the SDP literature \cite{BorweinWolkowicz1981,Sturm2000,SremacWoerdemanWolkowicz2021}. We first introduce facial reduction and singularity degree in \cref{sec:facial}, then prove the factor-space growth bound in \cref{sec:general-growth}. In \cref{sec:quartic-converse}, we characterize quartic growth under the width conditions $p>r$ and $p\geq\dim\ker Z^\star-1$, and show that the adaptive-stepsize gradient method \cite{DavisDrusvyatskiyJiang2025} converges rapidly near a minimizer of $\Phi_\rho$ in this case. 
We demonstrate the limits and sharpness of the results 
%and the sharpness of the threshold $p\geq \max\{r+1, \dim\ker Z^\star-1}$ of the quartic growth result  
in \cref{sec:examples}. 
%and conclude by verifying the Hessian-rank condition for the adaptive-gradient application in \cref{sec:hessian-rank}.
\subsection{Facial reduction and singularity degree}\label{sec:facial}
Recall that every face of $\Ssym^n_+$ is determined by a subspace $\Msp\subseteq\R^n$. Concretely, if $U$ has orthonormal columns spanning $\Msp$, this face is
\begin{equation}\label{eq:face}
 F(\Msp)=\{X\succeq0:\range X\subseteq \Msp\}
     =\{UGU^\top:G\succeq0\}.
\end{equation}
Recall the following fact for PSD matrices $W,X\succeq0$:
\begin{equation}\label{eq:PSDzero}
 \ip{W}{X}=\fnorm{W^{1/2}X^{1/2}}^2=0
 \quad\Longrightarrow\quad WX=0.
\end{equation}
Facial reduction \cite{BorweinWolkowicz1981,Pataki2013} is a sequence of steps that uses \eqref{eq:PSDzero} to reduce the optimal system
\begin{equation}\label{eq:optimal-system}
 X\succeq0,\qquad \A(X)=b,\qquad \ip{C}{X}=p^\star.
\end{equation}
At the $k$th step, suppose every solution of \eqref{eq:optimal-system} belongs to some face $F(\Msp)$. A matrix $W$ is a facial-reduction certificate at $\Msp$ if, for some $\lambda\in\R^m$ and $\gamma\in\R$,
\begin{equation}\label{eq:certificate}
\begin{aligned}
 W&=\A^*\lambda+\gamma C,
 & b^\top\lambda+\gamma p^\star&=0,\\
 U^\top WU&\succeq0,
 & \text{and}\quad U^\top WU&\neq0.
\end{aligned}
\end{equation}
Note that only $U^\top WU$ must be positive semidefinite; $W$ may be indefinite outside $\Msp$.

To go further, note that an optimal $X$ belongs to $F(\Msp)$ by assumption, so $X=UGU^\top$ with $G\succeq0$. We have the following:
\begin{equation}\label{eq:certificate-orthogonality}
 \ip{U^\top WU}{G}
 \overset{(a)}{=}\ip W X
 \overset{\mathclap{\eqref{eq:certificate}}}{=}\lambda^\top\A(X)+\gamma\ip C X
 \overset{\mathclap{\eqref{eq:optimal-system}}}{=}\lambda^\top b+\gamma p^\star
 \overset{\mathclap{\eqref{eq:certificate}}}{=}0.
\end{equation}
Here $(a)$ follows from $X=UGU^\top$ and cyclicity of the trace.
By \eqref{eq:PSDzero}, $(U^\top WU)G=0$. Hence each column of $G$ lies in $\ker(U^\top WU)$. We can then proceed to the next facial-reduction step with the subspace
\begin{equation}\label{eq:reduce-space}
 \Msp^+=U\ker(U^\top WU).
\end{equation}
A nonzero certificate exists whenever the reduced optimal system $\A(UGU^\top)=b$, $\ip{C}{UGU^\top}=p^\star$ has no $G\succ0$ in $\Ssym^{\dim\Msp}$, by separation of this affine space from the open positive-definite cone in $\Ssym^{\dim\Msp}$ \cite{BorweinWolkowicz1981,Pataki2013}. The reductions end at $F(\Vsp)$, since \cref{lem:maxrange} places every optimum there and $\bar X$ is positive definite on $\Vsp$.

Singularity degree counts the smallest number of these reductions needed to reach the optimal face. At each step, write $\mathcal N_j$ for the current subspace, starting from $\mathcal N_0=\R^n$.
The following definition uses the standard facial-step convention \cite{Sturm2000,SremacWoerdemanWolkowicz2021}.
\begin{definition}[Singularity degree of the optimal system]\label[definition]{def:sd}
The singularity degree $d$ is the smallest number of facial-reduction steps needed to reduce \eqref{eq:optimal-system} from $\Ssym^n_+$ to $F(\Vsp)$. Thus a shortest chain is
\begin{equation}\label{eq:chain}
 \R^n=\mathcal N_0\supsetneq \mathcal N_1\supsetneq\cdots\supsetneq \mathcal N_d=\Vsp.
\end{equation}
We set $d=0$ when an optimal matrix is positive definite.
\end{definition}

The following proposition identifies strict complementarity as the first level of the hierarchy. It also shows that a maximum-rank optimal slack always performs the first step of a shortest reduction sequence.
\begin{proposition}[Strict complementarity and the first reduction]\label[proposition]{prop:first-step}
Under attained strong duality,
\begin{equation}\label{eq:sdSC}
 d\leq1\quad\Longleftrightarrow\quad\text{strict complementarity}.
\end{equation}
Moreover, if $d\geq1$, a shortest chain \eqref{eq:chain} can start with a maximum-rank optimal dual slack $Z^\star$, with $\mathcal N_1=\ker Z^\star$.
\end{proposition}
\begin{proof}
We claim that every first-step certificate $W$ satisfies
\begin{equation}\label{eq:kernel-dominance}
 \ker Z^\star\subseteq\ker W.
\end{equation}

\noindent\textbf{Consequence of the kernel inclusion claim \eqref{eq:kernel-dominance}.}
Under strict complementarity, our maximum-rank choices satisfy $\ker Z^\star=\Vsp$. If $\Vsp=\R^n$, then $d=0$. Otherwise $Z^\star\neq0$ and is a first certificate: with $\Msp=\R^n$ and $U=I_n$, it satisfies \eqref{eq:certificate} for $\lambda=-y^\star$ and $\gamma=1$. Its kernel is $\Vsp$, so $d=1$. Conversely, if $d=1$, a first certificate $W$ has $\ker W=\Vsp$. Inclusion \eqref{eq:kernel-dominance}, together with complementarity $\Vsp\subseteq\Nsp=\ker Z^\star$, gives $\Nsp=\Vsp$ and hence strict complementarity. If $d=0$, an optimal $\bar X\succ0$ forces $Z^\star=0$, so strict complementarity also holds.

For $d\geq1$, a nonzero first certificate and \eqref{eq:kernel-dominance} ensure $Z^\star\neq0$, making it a valid first certificate. Start with a shortest chain \eqref{eq:chain}. By applying \eqref{eq:kernel-dominance} to its first certificate, $\Nsp\subseteq\mathcal N_1$. Replace this first subspace by $\Nsp$. For each subsequent certificate $W_j$, set $\Msp=\Nsp\cap\mathcal N_{j-1}$. Then $P_{\Msp}W_jP_{\Msp}\succeq0$, and $\Msp\cap\ker(P_{\Msp}W_jP_{\Msp})=\Nsp\cap\mathcal N_j$. The last subspace is $\Nsp\cap\Vsp=\Vsp$. Omitting steps that do not change the current subspace gives a chain of at most $d$ steps starting with $Z^\star$; minimality makes its length $d$.

\medskip
\noindent\textbf{Proof of the kernel inclusion claim \eqref{eq:kernel-dominance}.}
Let $W=\A^*\lambda+\gamma C\succeq0$ be any first certificate. For sufficiently small $t>0$, $1+t\gamma>0$, and
\begin{equation}\label{eq:slack-combination}
 \widetilde y(t):=\frac{y^\star-t\lambda}{1+t\gamma},\qquad
 C-\A^*\widetilde y(t)=\frac{Z^\star+tW}{1+t\gamma}\succeq0.
\end{equation}
The multiplier is optimal because the certificate equation $b^\top\lambda+\gamma p^\star=0$ gives
$b^\top\widetilde y(t)=(p^\star+t\gamma p^\star)/(1+t\gamma)=p^\star$.
The dual statement in \cref{lem:maxrange} therefore yields
$\ker Z^\star\subseteq\ker(C-\A^*\widetilde y(t))$.
For $v\in\ker Z^\star$, \eqref{eq:slack-combination} now gives $tWv=0$. Hence $v\in\ker W$, proving \eqref{eq:kernel-dominance}.
\end{proof}

\subsection{General growth bounds for nonzero singularity degree}\label{sec:general-growth}
We establish a factor-space error bound for $\Phi_\rho$ with exponent $1/2^d$, and transfer it to $R_{\mathrm P}$ and the objective gap on feasible factors.

\begin{theorem}[Factor-space error bounds]\label[theorem]{thm:general}
Assume attained strong duality. Let $\bar X=\bar Y\bar Y^\top$ have maximum optimal rank, let $Z^\star$ have maximum optimal dual rank, and let $p\geq r$. If the optimal system has singularity degree $d\geq1$, then for every $\rho>0$ there are $K,\varepsilon>0$ such that
\begin{equation}\label{eq:general-AL-bound}
 \dist(Y,\Ys)\leq K\Phi_\rho(Y)^{1/2^d}
 \qquad\text{whenever }\fnorm{Y-\bar Y}<\varepsilon.
\end{equation}
Consequently, locally,
\begin{align}
 \dist(Y,\Ys)&\leq K'R_{\mathrm P}(Y)^{1/2^d},\label{eq:general-primal-bound}\\
 \dist(Y,\Ys)&\leq K\bigl(f(Y)-p^\star\bigr)^{1/2^d}
 \quad\text{if }g(Y)=0.\label{eq:general-feasible-bound}
\end{align}
\end{theorem}

\begin{remark}[Why a direct factor proof matters]\label[remark]{rem:naive}
A naive argument would yield only $\dist(Y,\Ys)\leq K\Phi_\rho(Y)^{1/2^{d+2}}$. Indeed, the decomposition \eqref{eq:AL-decomposition} gives $\norm{g(Y)}\leq\sqrt{2\Phi_\rho(Y)/\rho}$ and $|f(Y)-p^\star|\leq\Phi_\rho(Y)+\norm{y^\star}\norm{g(Y)}$, so locally $R_{\mathrm P}(Y)\leq C\Phi_\rho(Y)^{1/2}$. Next, using the matrix-space error bound \eqref{eq:Sturm-intro} \cite{Sturm2000,SremacWoerdemanWolkowicz2021,Lourenco2021} and the factor growth bound \eqref{eq:toy} \cite[Lemma 4.4]{BaiDuchiMei2019}, we have
\[
 \dist(YY^\top,\Xs)\leq K R_{\mathrm P}(Y)^{1/2^d},\qquad
 \dist(Y,\Ys)\leq C\dist(YY^\top,\Xs)^{1/2}.
\]
Combining these inequalities gives the stated naive bound: one square root comes from the squared feasibility residual, and the other from lifting matrices to factors. In contrast, for $d\geq1$, the direct factor argument in \cref{thm:general} avoids both losses and gives exponent $1/2^d$.
\end{remark}

\begin{remark}[The degree-zero case]\label[remark]{rem:degree-zero}
If an optimal matrix is positive definite, then $d=0$ in \cref{def:sd}, $\bar X\succ0$, and $Z^\star=0$. Apply \cref{lem:implicit-correction} to $h(Y)=g(Y)$ with codomain $\range\A$. Its differential at $\bar Y$ maps onto this range: for any $G\in\Ssym^n$, the direction $H=\tfrac12G\bar X^{-1}\bar Y$ satisfies $\bar YH^\top+H\bar Y^\top=G$. Thus every nearby $Y$ admits a nearby feasible $\widehat Y$ with $\fnorm{Y-\widehat Y}\leq K\norm{g(Y)}$. Since $Z^\star=0$, \cref{prop:residual} implies $\widehat Y\in\Ys$. Consequently, $\dist(Y,\Ys)\leq K\norm{g(Y)}\leq KR_{\mathrm P}(Y)$ and, using $\Phi_\rho(Y)=(\rho/2)\norm{g(Y)}^2$, $\dist(Y,\Ys)\leq K'\Phi_\rho(Y)^{1/2}$.
\end{remark}

The proof has three steps. First, recall from \cref{lem:maxrange} that $\Ys=\{Y:P_{\Vsp^\perp}Y=0,\ g(Y)=0\}$. We prove the linear error bound $\dist(Y,\Ys)\leq K(\fnorm{P_{\Vsp^\perp}Y}+\norm{g(Y)})$ in \eqref{eq:repair-bound}. Next, along a shortest chain $\R^n=\mathcal N_0\supsetneq\cdots\supsetneq\mathcal N_d=\Vsp$, we decompose $Y=P_{\Vsp}Y+\sum_{j=1}^dP_{\Esp_j}Y$, where $\Esp_j=\mathcal N_{j-1}\cap\mathcal N_j^\perp$ is the subspace removed at step $j$. Finally, the recursion $a_j^2\leq C_j(|\ip{W_j}{YY^\top}|+\sum_{i<j}a_i)$ in \eqref{eq:certificate-recursion} controls the component norms $a_j=\fnorm{P_{\Esp_j}Y}$. At the first step, $\mathcal N_1=\ker Z^\star$ gives $a_1\leq C\Phi_\rho(Y)^{1/2}$ by \eqref{eq:first-factor-bound}; each later step takes one further square root. The resulting bound on $\fnorm{P_{\Vsp^\perp}Y}$ and the linear error bound \eqref{eq:repair-bound} yield \eqref{eq:general-AL-bound}.

\subsubsection{Linear error bound for \texorpdfstring{$\Ys$}{Y-star}}\label{sec:repair}
We establish the following linear error bound for $\Ys$.
\begin{lemma}[Local linear error bound for \texorpdfstring{$\Ys$}{Y-star}]\label[lemma]{lem:repair} 
There are $K,\varepsilon>0$ such that
\begin{equation}\label{eq:repair-bound}
 \dist(Y,\Ys)
 \leq K\left(\fnorm{P_{\Vsp^\perp}Y}+\norm{g(Y)}\right)
 \qquad\text{if }\fnorm{Y-\bar Y}<\varepsilon.
\end{equation}
\end{lemma}
\begin{proof}
\NoEndMark
If $r=0$, $\Ys=\{0\}$ and the bound is immediate. Otherwise use $U$ and $\A_{\Vsp}$ from \eqref{eq:reduced-map}, and set $\bar B=U^\top\bar Y$. Consider
\begin{equation}\label{eq:reduced-correction-map}
 h:\R^{r\times p}\to\range\A_{\Vsp},
 \qquad h(B):=\A_{\Vsp}(BB^\top)-b.
\end{equation}
The codomain is valid because $b=\A_{\Vsp}(\bar B\bar B^\top)$. Part 1 of \cref{lem:manifold}, with differential \eqref{eq:reduced-differential}, makes $Dh(\bar B)$ onto $\range\A_{\Vsp}$. Apply \cref{lem:implicit-correction} to $B=U^\top Y$ to obtain a nearby $\widehat B$ satisfying
\begin{equation}\label{eq:reduced-factor-correction}
 \A_{\Vsp}(\widehat B\widehat B^\top)=b,
 \qquad \fnorm{B-\widehat B}\leq K\norm{h(B)}.
\end{equation}
By \cref{lem:maxrange}, $U\widehat B\in\Ys$. Moreover, the map $Y\mapsto YY^\top$ is Lipschitz on bounded sets: $\fnorm{Y_1Y_1^\top-Y_2Y_2^\top}\leq(\fnorm{Y_1}+\fnorm{Y_2})\fnorm{Y_1-Y_2}$. Thus
\begin{equation}\label{eq:repair-residual}
\begin{aligned}
 \norm{h(B)}
 &=\norm{\A(P_{\Vsp}YY^\top P_{\Vsp})-b}\\
 &\leq\norm{g(Y)}
 +\norm{\A(P_{\Vsp}YY^\top P_{\Vsp}-YY^\top)}
 \leq\norm{g(Y)}+C\fnorm{P_{\Vsp^\perp}Y}.
\end{aligned}
\end{equation}
Using $Y-U\widehat B=P_{\Vsp^\perp}Y+U(B-\widehat B)$ and \eqref{eq:reduced-factor-correction}--\eqref{eq:repair-residual},
\begin{equation}\label{eq:repair-distance-chain}
\begin{aligned}
 \dist(Y,\Ys)&\leq\fnorm{Y-U\widehat B}\\
 &\leq\fnorm{P_{\Vsp^\perp}Y}+\fnorm{U(B-\widehat B)}
 =\fnorm{P_{\Vsp^\perp}Y}+\fnorm{B-\widehat B}\\
 &\leq\fnorm{P_{\Vsp^\perp}Y}+K\norm{h(B)}
 \leq K'\bigl(\fnorm{P_{\Vsp^\perp}Y}+\norm{g(Y)}\bigr).
\end{aligned}
\end{equation}
This proves \eqref{eq:repair-bound}.\nobreak\hfill\proofbox
\end{proof}
The correction acts on $\range\A_{\Vsp}$, so it allows redundant equality constraints without requiring LICQ.

\subsubsection{Estimates along facial reduction}\label{sec:facial-estimates}
For $d\geq1$, take the shortest chain from \cref{prop:first-step}, with first certificate $W_1=Z^\star$. For $j=1,\ldots,d$, write
\begin{equation}\label{eq:removed-components}
 \Esp_j=\mathcal N_{j-1}\cap \mathcal N_j^\perp,\qquad
 a_j=\fnorm{P_{\Esp_j}Y},\qquad
 T_j=P_{\mathcal N_{j-1}^\perp}Y.
\end{equation}
The spaces $\Esp_j$ are mutually orthogonal and their direct sum is $\Vsp^\perp$. The matrix $P_{\mathcal N_{j-1}}W_jP_{\mathcal N_{j-1}}$ is positive semidefinite, its kernel within $\mathcal N_{j-1}$ is $\mathcal N_j$, and it is positive definite on $\Esp_j$. Consequently, for some $\mu_j>0$,
\begin{equation}\label{eq:certificate-positive}
 \mu_j a_j^2
 \leq\ip{W_j}{(P_{\mathcal N_{j-1}}Y)(P_{\mathcal N_{j-1}}Y)^\top}.
\end{equation}
Expanding $P_{\mathcal N_{j-1}}Y=Y-T_j$ gives the inequality $|\ip{W_j}{(P_{\mathcal N_{j-1}}Y)(P_{\mathcal N_{j-1}}Y)^\top-YY^\top}|\leq2\norm{W_j}_{\mathrm{op}}\fnorm Y\fnorm{T_j}+\norm{W_j}_{\mathrm{op}}\fnorm{T_j}^2\leq C_j\fnorm{T_j}$ on a fixed bounded neighborhood of $\bar Y$. By the orthogonality in \eqref{eq:removed-components}, $\fnorm{T_j}^2=\sum_{i<j}a_i^2$, hence $\fnorm{T_j}\leq\sum_{i<j}a_i$. Combining these inequalities with \eqref{eq:certificate-positive} yields
\begin{equation}\label{eq:certificate-recursion}
 a_j^2\leq C_j\left(|\ip{W_j}{YY^\top}|+\sum_{i<j}a_i\right).
\end{equation}

\begin{proof}[Proof of \cref{thm:general}]
Work in a neighborhood where $\Phi_\rho(Y)\leq1$. By $\mathcal N_1=\ker Z^\star$ and $a_1=\fnorm{P_{\mathcal N_1^\perp}Y}$, the smallest positive eigenvalue of $Z^\star$ bounds $a_1^2$ by a constant times $\ip{Z^\star}{YY^\top}$. Using \eqref{eq:AL-decomposition}, we obtain
\begin{equation}\label{eq:first-factor-bound}
 a_1^2\leq C\ip{Z^\star}{YY^\top}\overset{\eqref{eq:AL-decomposition}}{\leq} C\Phi_\rho(Y).
\end{equation}
For $j\geq2$, write $W_j=\A^*\lambda_j+\gamma_jC$ as in \eqref{eq:certificate}. Using \eqref{eq:slack-residual-identity} and \eqref{eq:AL-intro} gives the exact identity
\begin{equation}\label{eq:later-certificate-identity}
 \ip{W_j}{YY^\top}
 =(\lambda_j+\gamma_jy^\star)^\top g(Y)
 +\gamma_j\ip{Z^\star}{YY^\top}.
\end{equation}
Therefore $|\ip{W_j}{YY^\top}|\leq C_j\Phi_\rho(Y)^{1/2}$. Together with \eqref{eq:certificate-recursion} and \eqref{eq:first-factor-bound}, induction gives
\begin{equation}\label{eq:induction-bound}
 a_j\leq C_j'\Phi_\rho(Y)^{1/2^j},\qquad j=1,\ldots,d.
\end{equation}
Indeed, for $j\geq2$, both $\Phi_\rho(Y)^{1/2}$ and every earlier $a_i$ are bounded by a constant times $\Phi_\rho(Y)^{1/2^{j-1}}$ when $0\leq\Phi_\rho(Y)\leq1$. Taking a square root proves the next step. Orthogonality now yields
\begin{equation}\label{eq:range-bound}
 \fnorm{P_{\Vsp^\perp}Y}\leq\sum_{j=1}^d a_j
 \leq C\Phi_\rho(Y)^{1/2^d}.
\end{equation}
Apply \cref{lem:repair} and $\norm{g(Y)}\leq\sqrt{2\Phi_\rho(Y)/\rho}$ to obtain \eqref{eq:general-AL-bound}. The residual comparison and the feasible identity in \cref{prop:residual} prove \eqref{eq:general-primal-bound} and \eqref{eq:general-feasible-bound}.
\end{proof}

\subsection{Quartic growth and its converse}\label{sec:quartic-converse}
In this subsection, we present and prove the quartic-growth characterization. Combined with the recent adaptive-stepsize gradient method of Davis, Drusvyatskiy, and Jiang \cite{DavisDrusvyatskiyJiang2025}, the quartic bound yields fast local convergence of the method for the objective $\Phi_\rho$. Thus, we expect fast methods using the Burer--Monteiro parametrization for solving degenerate SDPs with singularity degree two.\footnote{An additional technical condition, constancy of the Hessian rank along nearby minimizers, can be verified directly; see \cref{lem:hessian-rank}.}

A growth exponent $q$ for $\Phi_\rho$ (or $f-p^\star$) is \emph{sharp} if the local bound $\Phi_\rho(Y)\geq c\,\dist(Y,\Ys)^q$ (or $f(Y)-p^\star\geq c\,\dist(Y,\Ys)^q$ for feasible $Y$) holds and every smaller positive exponent fails on the respective domain.
\begin{theorem}[Quartic growth and singularity degree]\label[theorem]{thm:quartic-converse}
Under the assumptions of \cref{thm:general}, suppose $p>r$. If $d=2$, then there are $c,\varepsilon>0$ such that
\begin{equation}\label{eq:quartic-growth}
 \Phi_\rho(Y)\geq c\,\dist(Y,\Ys)^4
 \qquad\text{whenever }\fnorm{Y-\bar Y}<\varepsilon,
\end{equation}
and the exponent four is sharp. If, in addition, $p\geq\dim\ker Z^\star-1$, then \eqref{eq:quartic-growth} holds if and only if $d\leq2$; in this regime, its exponent four is sharp if and only if $d=2$.

If LICQ holds at $\bar Y$, all these statements also hold for $f-p^\star$ restricted to the feasible factors of \eqref{prob:bm}.
\end{theorem}
A quadratic lower bound implies a quartic lower bound locally, so the sharp-exponent statement distinguishes degree two from degrees zero and one. \Cref{ex:five} shows that the sufficient width threshold $p\geq\dim\ker Z^\star-1$ is sharp for the augmented-Lagrangian converse.

The proof constructs a curve at distance of order $|t|$ with $\Phi_\rho=O(t^8)$ when $d>2$. The width condition supplies enough unused columns to represent the PSD perturbation needed for this curve.

\subsubsection{Proof of the augmented-Lagrangian statements}
\begin{proof}
\NoEndMark
\noindent\textbf{Step 1. Quartic growth and sharpness at degree two.}
If $d\leq1$, \cref{thm:quadratic} gives quadratic growth, hence a quartic lower bound locally, and four is not the sharp exponent. If $d=2$, \cref{thm:general} gives the quartic lower bound. Strict complementarity then fails by \cref{prop:first-step}. Choose unit vectors $v\in\Nsp\cap\Vsp^\perp$ and $a\in\ker\bar Y$. Along $Y(t)=\bar Y+tva^\top$,
\begin{equation}\label{eq:quartic-line}
 \Phi_\rho(Y(t))
 =\frac{\rho}{2}t^4\norm{\A(vv^\top)}^2,
 \qquad \dist(Y(t),\Ys)=|t|.
\end{equation}
Indeed, $\bar Ya=0$ and $\norm a=1$ give $Y(t)Y(t)^\top=\bar X+t\bar Ya\,v^\top+tv a^\top\bar Y^\top+t^2v a^\top a v^\top=\bar X+t^2vv^\top$. Also $Z^\star\bar Y=0$ and $Z^\star v=0$, so \eqref{eq:AL-decomposition} yields the formula for $\Phi_\rho$. Since every optimal factor has columns in $\Vsp$,
$|t|=\fnorm{P_{\Vsp^\perp}Y(t)}\leq\dist(Y(t),\Ys)\leq\fnorm{Y(t)-\bar Y}=|t|$,
which proves the distance equality. The coefficient is positive: if $\A(vv^\top)=0$, then $\bar X+t^2vv^\top$ would be a feasible complementary matrix of rank greater than $r$, contradicting maximality. Thus the exponent four is sharp.

\medskip
\noindent\textbf{Step 2. The obstruction that rules out quartic growth.}
For the converse, assume $d>2$ and $p\geq\dim\ker Z^\star-1$. We shall construct a curve $Y(t)$ whose distance to $\Ys$ is of order $|t|$, while $\Phi_\rho(Y(t))=O(t^8)$, ruling out quartic growth. Recall $\Nsp=\ker Z^\star$, and set $\Esp=\Nsp\cap\Vsp^\perp$. After an orthogonal change of factor columns, write
\begin{equation}\label{eq:active-columns}
 \bar Y=[B\ \ 0],\qquad B\in\R^{n\times r},\quad\range B=\Vsp.
\end{equation}
On matrices $K=[K_0\ \ 0]$ with columns in $\Nsp$, define
\begin{equation}\label{eq:linearized-map}
 \mathcal D(K)=\A(\bar YK^\top+K\bar Y^\top).
\end{equation}
\noindent\emph{Claim.} There exist a nonzero $Q\succeq0$ supported in $\Esp$, with $\rank Q\leq p-r$, and a nonzero matrix $K=[K_0\ \ 0]$ with columns in $\Nsp$ such that
\begin{equation}\label{eq:second-order-cancel}
 \A(Q+\bar YK^\top+K\bar Y^\top)=0.
\end{equation}
We first derive the contradiction from the claim; Steps 3 and 4 then prove the claim. The rank bound permits a factorization $Q=HH^\top$ with $H=[0\ \ H_1]$ supported in $\Esp$ and using only the last $p-r$ columns. The disjoint column supports give
\begin{equation}\label{eq:no-cross}
 \bar YH^\top=0,\qquad HK^\top=0.
\end{equation}
All columns of $Y(t)=\bar Y+tH+t^2K$ lie in $\Nsp$, so $\ip{Z^\star}{Y(t)Y(t)^\top}=0$. Using \eqref{eq:no-cross} and $HH^\top=Q$, direct multiplication gives $Y(t)Y(t)^\top=\bar X+t^2(Q+\bar YK^\top+K\bar Y^\top)+t^4KK^\top$. Using \eqref{eq:second-order-cancel}, $\ip{Z^\star}{Y(t)Y(t)^\top}=0$, and the residual formula \eqref{eq:AL-decomposition}, we obtain
\begin{equation}\label{eq:eighth-obstruction}
 g(Y(t))=t^4\A(KK^\top),\qquad
 \Phi_\rho(Y(t))=\frac{\rho}{2}t^8\norm{\A(KK^\top)}^2.
\end{equation}
Since $H\neq0$ is supported in $\Esp\perp\Vsp$,
\begin{equation}\label{eq:transverse-distance}
 \dist(Y(t),\Ys)\geq\fnorm{P_{\Vsp^\perp}Y(t)}
 \geq |t|\fnorm H-t^2\fnorm K.
\end{equation}
Comparison with $\bar Y$ gives $\dist(Y(t),\Ys)\leq\fnorm{Y(t)-\bar Y}\leq |t|\fnorm H+t^2\fnorm K$. Together with \eqref{eq:transverse-distance}, this yields $c|t|\leq\dist(Y(t),\Ys)\leq C|t|$ for small $t$. By \eqref{eq:eighth-obstruction}, $\Phi_\rho(Y(t))\leq C't^8$, ruling out a quartic lower bound. Step 3 constructs $Q$ and $K$, and Step 4 proves the rank bound $\rank Q\leq p-r$.

\medskip
\noindent\textbf{Step 3. Proof of the claim: construction of $Q$ and $K$.}
We first derive the explicit form of $\ker\mathcal D^*$ and use it to define the subspace $\mathcal T$ in \eqref{eq:compression-subspace}, which represents candidate second facial-reduction certificates. Since $d>2$, this subspace contains no operator positive definite on $\Esp$. Separation then produces a nonzero $Q\succeq0$ supported in $\Esp$ with $\A(Q)\perp\ker\mathcal D^*$. Thus $\A(Q)\in(\ker\mathcal D^*)^\perp=\range\mathcal D$, and choosing $K$ with $\mathcal D(K)=-\A(Q)$ gives \eqref{eq:second-order-cancel}.

Use the Frobenius inner product $\ip{U}{V}=\tr(U^\top V)$ on the matrix domain of $\mathcal D$. For $K=[K_0\ \ 0]$ in this domain, the adjoint identity gives $\lambda^\top\mathcal D(K)=\ip{\A^*\lambda}{\bar YK^\top+K\bar Y^\top}=2\ip{\A^*\lambda B}{K_0}=2\ip{P_{\Nsp}\A^*\lambda B}{K_0}$. Hence $\mathcal D^*\lambda=[2P_{\Nsp}\A^*\lambda B\ \ 0]$, and
\begin{equation}\label{eq:annihilator}
 \ker\mathcal D^*
 =\{\lambda\in\R^m:P_{\Nsp}\A^*\lambda B=0\}.
\end{equation}
Since $\range B=\Vsp\subseteq\Nsp$, for $\lambda\in\ker\mathcal D^*$ we have $P_{\Nsp}\A^*\lambda P_{\Nsp}=P_{\Esp}\A^*\lambda P_{\Esp}$. In particular, $P_{\Nsp}\A^*\lambda P_{\Nsp}P_{\Vsp}=0$.
It also implies
\begin{equation}\label{eq:lambda-rhs}
 \lambda^\top b=\ip{\A^*\lambda}{BB^\top}=0.
\end{equation}
Consider the linear subspace of symmetric operators on $\Esp$,
\begin{equation}\label{eq:compression-subspace}
 \mathcal T=\{P_{\Esp}\A^*\lambda P_{\Esp}:\lambda\in\ker\mathcal D^*\}.
\end{equation}
It contains no operator positive definite on $\Esp$. Otherwise $P_{\Nsp}\A^*\lambda P_{\Nsp}\succeq0$ and $\Nsp\cap\ker(P_{\Nsp}\A^*\lambda P_{\Nsp})=\Vsp$. Together with \eqref{eq:lambda-rhs}, the certificate conditions \eqref{eq:certificate} with $\gamma=0$ would make $\A^*\lambda$ a second certificate reaching $\Vsp$ after the first certificate $Z^\star$, giving $d\leq2$.

Separate $\mathcal T$ from the open positive-definite cone on $\Esp$. Because $\mathcal T$ is a subspace, the separating functional is zero on $\mathcal T$ and nonnegative on positive-definite matrices. It is therefore represented by a nonzero $Q\succeq0$ supported in $\Esp$, satisfying
\begin{equation}\label{eq:Q-orthogonality}
 \ip{Q}{\A^*\lambda}=0
 \quad\text{for all }\lambda\in\ker\mathcal D^*.
\end{equation}
Since $(\ker\mathcal D^*)^\perp=\range\mathcal D$, \eqref{eq:Q-orthogonality} implies $\A(Q)\in\range\mathcal D$. Hence a matrix $K=[K_0\ \ 0]$ supported in $\Nsp$ can be chosen to satisfy \eqref{eq:second-order-cancel}. It is nonzero: otherwise $\A(Q)=0$, and $\bar X+Q$ would be an optimal matrix of rank $r+\rank Q>r$.

\medskip
\noindent\textbf{Step 4. Proof of the claim: the rank bound.}
Let $W_0=\A^*\lambda_0+\gamma_0C$ be the second certificate in a shortest facial-reduction chain whose first certificate is $Z^\star$. Its projected matrix satisfies $P_{\Nsp}W_0P_{\Nsp}\succeq0$ and $P_{\Nsp}W_0P_{\Nsp}\neq0$. Since $d>2$, the next subspace $\Nsp\cap\ker(P_{\Nsp}W_0P_{\Nsp})$ strictly contains $\Vsp$. Put $\eta=\lambda_0+\gamma_0y^\star$. Then $P_{\Nsp}W_0P_{\Nsp}=P_{\Nsp}\A^*\eta P_{\Nsp}$ because $Z^\star$ vanishes on $\Nsp$. Moreover, $\ip{P_{\Nsp}W_0P_{\Nsp}}{\bar X}=\lambda_0^\top b+\gamma_0p^\star=0$. By \eqref{eq:PSDzero}, $(P_{\Nsp}W_0P_{\Nsp})\bar X=0$, so $P_{\Nsp}\A^*\eta B=0$. Thus $\eta\in\ker\mathcal D^*$ by \eqref{eq:annihilator}, and
\begin{equation}\label{eq:second-certificate-rank}
 T_0:=P_{\Esp}\A^*\eta P_{\Esp}\in\mathcal T,\qquad
 T_0\succeq0,\quad T_0\neq0,\quad\ip{Q}{T_0}=0.
\end{equation}
By \eqref{eq:PSDzero}, $\range Q\subseteq\ker T_0$ inside $\Esp$. Consequently,
\begin{equation}\label{eq:obstruction-rank}
 \rank Q\leq\dim\Esp-1=\dim\Nsp-r-1\leq p-r.
\end{equation}
This completes the proof of the claim in Step 2 and hence the converse.\nobreak\hfill\proofbox
\end{proof}

\subsubsection{Feasible factors under LICQ}\label{sec:quartic-licq}
\begin{proof}[Proof of the LICQ statements in \cref{thm:quartic-converse}]
By \cref{lem:licq-transfer} with $q=4$, a quartic lower bound for $\Phi_\rho$ is equivalent to the same bound for the feasible objective. Thus, the quartic growth of $f-p^\star$ is equivalent to $d\leq 2$ for $p\geq \max\{r+1,\dim \ker Z^\star -1\}$. By the same lemma, the sharp quartic growth of $\Phi_\rho$ is equivalent to the sharp quartic growth of $f-p^\star$. Indeed, if one has lower-order growth, the other has the same lower-order growth or at least quadratic growth, violating the sharpness of quartic growth. Hence, the statements concerning sharp quartic growth also hold for $f-p^\star$ on the feasible factors of \eqref{prob:bm}.
%
%This proves the width-qualified equivalence.

%For sharpness when $d=2$, the augmented-Lagrangian result gives sharp exponent four for $\Phi_\rho$. If the feasible objective admitted a local $q$-power lower bound with $2\leq q<4$, \cref{lem:licq-transfer} would give the same exponent for $\Phi_\rho$, a contradiction. A bound with $0<q<2$ would imply a quadratic lower bound locally, which is also excluded. Thus the feasible objective has sharp exponent four. Finally, if $f-p^\star$ has sharp quartic growth, we must have $d\leq 2$. However, when $d\leq1$, \cref{thm:quadratic} implies quadratic growth, which is excluded by sharpness. So $d=2$. 
%For the converse, if $f-p^\star$ has quartic growth, we must have $d\leq 2$, When $d\leq1$, it has quadratic growth by \cref{thm:quadratic}.
\end{proof}

\begin{remark}[Sharp eighth-order growth at degree three]\label[remark]{rem:degree-three}
If $d=3$, $p>r$, and $p\geq\dim\ker Z^\star-1$, then $\Phi_\rho$ has sharp local growth exponent eight at $\bar Y$. Indeed, \cref{thm:general} gives $\Phi_\rho(Y)\geq c\,\dist(Y,\Ys)^8$, while in the proof of \cref{thm:quartic-converse}, the curve constructed in \eqref{eq:eighth-obstruction}--\eqref{eq:transverse-distance} satisfies $\Phi_\rho(Y(t))\leq C|t|^8$ and $\dist(Y(t),\Ys)\geq c|t|$. Hence $\Phi_\rho(Y(t))/\dist(Y(t),\Ys)^q\leq C'|t|^{8-q}\to0$ for every $0<q<8$. Under LICQ, \cref{lem:licq-transfer} gives the same sharp exponent for $f-p^\star$ on feasible factors: any smaller exponent $q\geq2$ would transfer to $\Phi_\rho$, while a bound with $q<2$ would imply a quadratic lower bound locally.
\end{remark}

\subsubsection{Constant rank condition}\label{sec:hessian-rank}
To apply the adaptive-stepsize gradient method of \cite{DavisDrusvyatskiyJiang2025} to $\Phi_\rho$ in the quartic-growth case, we verify the additional constant rank condition in \cite[Corollary 2]{DavisDrusvyatskiyJiang2025}.
\begin{lemma}[Constant Hessian rank]\label[lemma]{lem:hessian-rank}
For fixed $\rho>0$ and optimal multiplier $y^\star$, the Hessian $\nabla^2\Phi_\rho(Y)$ has constant rank for $Y\in\Ys$ sufficiently close to $\bar Y$.
\end{lemma}
\begin{proof}
\NoEndMark
Nearby optimal factors satisfy $\range Y=\Vsp$ by \cref{lem:maxrange} and continuity of singular values. Set $\Esp=\Nsp\cap\Vsp^\perp$ and
\[
 \mathcal W=\{W\in\Ssym^n:\range W\subseteq\Nsp,\quad P_{\Esp}WP_{\Esp}=0\}.
\]
By choosing orthonormal bases of $\Vsp$ and $\Esp$, we can readily verify that $H\mapsto YH^\top+HY^\top$, for $\range H\subseteq\Nsp$, has image $\mathcal W$. Thus \eqref{eq:AL-hessian} and rank-nullity give
\begin{equation}\label{eq:hessian-rank}
 \rank\nabla^2\Phi_\rho(Y)
 =(n-\dim\Nsp)p+\rank(\A|_{\mathcal W}),
\end{equation}
which is independent of $Y$. Here $\A|_{\mathcal W}$ is the map $\A$ restricted to $\mathcal W$.
\nobreak\hfill\proofbox
\end{proof}

%\begin{samepage}
\subsection{Examples and the limits of the guaranteed exponent}\label{sec:examples}
We first give a small example to distinguish a growth guarantee from a sharp growth exponent, which also shows the sharpness of the width threshold $p\geq \max\{r+1, \; \dim \ker Z^\star -1\}$ in \cref{thm:quartic-converse}. We then extend the construction to a family at every higher degree. 

\begin{proposition}[A $5\times5$ SDP with rank-dependent growth]\label[proposition]{ex:five}
There exists a $5\times5$ SDP with attained strong duality, a unique rank-one primal optimum, maximum optimal dual-slack rank one, and singularity degree three such that, for every $\rho>0$, $\Phi_\rho$ has sharp local growth exponent four at factor width $p=2$ and eight at every width $p\geq3$, at every optimal factor.
\end{proposition}
%\end{samepage}
For this SDP, $r=1$ and $\dim\ker Z^\star=4$. The width condition $p>r$ and $p\geq\dim\ker Z^\star-1$ in \cref{thm:quartic-converse} therefore reduces to $p\geq3$. At $p=2>r$, one below that threshold, quartic growth holds despite $d=3$. The threshold is therefore \emph{sharp} in general.
\begin{proof}
\noindent\textbf{Step 1. The SDP and its optimum.}
Index rows and columns by $d,c,u,v,q$, and let $e_d,e_c,e_u,e_v,e_q$ denote the corresponding standard basis vectors of $\R^5$. Consider the SDP $\min_{X\in\Ssym^5}X_{dd}$ subject to
\begin{subequations}\label{eq:five-constraints}
\begingroup
\makeatletter\tagsleft@false\makeatother
% Remove excess leading display glue only in the paired constraint block (4.41).
\setlength{\abovedisplayskip}{0pt}
\setlength{\abovedisplayshortskip}{0pt}
\par\vspace{-6pt}\noindent\begin{minipage}[t]{.49\linewidth}
\begin{align}
 X&\succeq0,\label{eq:five-psd}\\
 X_{qq}&=1,\label{eq:five-normalization}\\
 X_{cc}&=X_{dq},\label{eq:five-link-c}\\
 X_{uu}+X_{vv}&=X_{cq},\label{eq:five-link-uv}
\end{align}
\end{minipage}\hfill
\begin{minipage}[t]{.49\linewidth}
\begin{align}
 X_{uu}-X_{vv}&=0,\label{eq:five-balance}\\
 2X_{uv}&=0,\label{eq:five-cross}\\
 X_{uq}&=0,\label{eq:five-orth-u}\\
 X_{vq}&=0.\label{eq:five-orth-v}
\end{align}
\end{minipage}\par
\endgroup
\end{subequations}
The objective is nonnegative by \eqref{eq:five-psd}, and $\bar X=e_qe_q^\top$ is feasible with objective zero. Every optimal $X$ has $X_{dd}=0$, so positive semidefiniteness forces its $d$ row and column to vanish. Then \eqref{eq:five-link-c} gives $X_{cc}=0$, so its $c$ row and column vanish. Equation \eqref{eq:five-link-uv} now gives $X_{uu}+X_{vv}=0$; both diagonal entries are nonnegative, so the $u$ and $v$ rows and columns also vanish. Finally, \eqref{eq:five-normalization} gives $X=\bar X$. Thus the primal optimum is unique and $r=1$. The dual multiplier zero has slack $Z^\star=e_de_d^\top$, so attained strong duality holds with $p^\star=0$.

\noindent\textbf{Step 2. Dual-slack rank and singularity degree.}
Let $W_1=\A^*\lambda_1+\gamma_1C\succeq0$ be a first facial-reduction certificate. By \eqref{eq:certificate-orthogonality} with $\Msp=\R^5$ and $U=I_5$, $(W_1)_{qq}=\ip{W_1}{\bar X}=0$. Hence $W_1e_q=0$ by \eqref{eq:PSDzero}, so its entire $q$ row and column vanish. Thus the multipliers in $\lambda_1$ corresponding to \eqref{eq:five-normalization}--\eqref{eq:five-link-uv} and \eqref{eq:five-orth-u}--\eqref{eq:five-orth-v} are zero. The remaining principal block indexed by $u,v$ has the form
\[
 \begin{pmatrix}(W_1)_{uu}&(W_1)_{uv}\\(W_1)_{vu}&(W_1)_{vv}\end{pmatrix}
 =\begin{pmatrix}\eta&\zeta\\\zeta&-\eta\end{pmatrix}\succeq0,
\]
where $\eta,\zeta$ are the multipliers in $\lambda_1$ for \eqref{eq:five-balance}--\eqref{eq:five-cross}. Its trace is zero, so $\eta=\zeta=0$. Combining the above, $W_1$ is a positive multiple of $e_de_d^\top$. Every nonzero optimal dual slack is a first certificate, so $Z^\star=e_de_d^\top$ has maximum rank one and the first reduction removes only $e_d$.

Let $W_2=\A^*\lambda_2+\gamma_2C$ be a second certificate, required to be PSD only on $e_d^\perp:=\{z\in\R^5:z_d=0\}$. Following the argument for the first certificate, all multipliers in $\lambda_2$ except the one for \eqref{eq:five-link-c} are zero. This multiplier can be positive because entries with index $d$ do not affect positivity on this subspace. The coefficient matrix $A_c=e_ce_c^\top-\tfrac12(e_de_q^\top+e_qe_d^\top)$ satisfies $z^\top A_cz=z_c^2$ there, so taking $W_2=A_c$ removes $e_c$. After removing $e_c$, we can use \eqref{eq:five-link-uv} to remove $e_u,e_v$ together in the third step.

The shortest chain thus has length three and $d=3$:
\begin{equation}\label{eq:five-chain}
 \R^5\longrightarrow\Span\{e_c,e_u,e_v,e_q\}
 \longrightarrow\Span\{e_u,e_v,e_q\}\longrightarrow\Span\{e_q\}.
\end{equation}

\noindent\textbf{Step 3. Quartic growth at width two.}
Write $y_d,y_c,y_u,y_v,y_q\in\R^2$ for the rows of $Y$, and put $\delta=\sqrt{\Phi_\rho(Y)}$. Near an optimal factor, \eqref{eq:AL-decomposition} gives $\norm{y_d}\leq\delta$ and bounds every equality residual in \eqref{eq:five-constraints} by $C\delta$. In particular, \eqref{eq:five-normalization}--\eqref{eq:five-link-c} give
\begin{equation}\label{eq:five-small-rows}
 \norm{y_c}^2\leq|\ip{y_d}{y_q}|+C\delta\leq C\delta,
 \qquad |\norm{y_q}^2-1|\leq C\delta.
\end{equation}
Choose orthonormal coordinates with $y_q=(\norm{y_q},0)$, $y_u=(y_{u1},y_{u2})$ and $y_v=(y_{v1},y_{v2})$. Since $\norm{y_q}$ is bounded away from zero, \eqref{eq:five-orth-u}--\eqref{eq:five-orth-v} give $|y_{u1}|+|y_{v1}|\leq C\delta$. From \eqref{eq:five-balance}--\eqref{eq:five-cross} and this bound, we have
\begin{equation}\label{eq:five-isotropy}
 |y_{u2}^2-y_{v2}^2|+|2y_{u2}y_{v2}|\leq C\delta.
\end{equation}
Consequently,
\begin{equation}\label{eq:scalar-identity}
 (y_{u2}^2+y_{v2}^2)^2=(y_{u2}^2-y_{v2}^2)^2+4y_{u2}^2y_{v2}^2\leq C\delta^2,
\end{equation}
so $\norm{y_u}^2+\norm{y_v}^2\leq C\delta$. Let $\widehat Y$ have row $\widehat y_q=y_q/\norm{y_q}$ and all other rows zero. Then $\widehat Y\in\Ys$, and
\[
 \dist(Y,\Ys)^2\leq\fnorm{Y-\widehat Y}^2=\sum_{i\in\{d,c,u,v\}}\norm{y_i}^2+(\norm{y_q}-1)^2\leq C\delta.
\]
Since $\delta=\sqrt{\Phi_\rho(Y)}$, this proves the quartic lower bound.

\noindent\textbf{Step 4. Sharpness at each width.}
For width two, choose orthonormal $e_1,e_2\in\R^2$ with $e_1$ the reference optimal $y_q$ row, and define the feasible curve $Y(t)$ by
\begin{equation}\label{eq:five-quartic-curve}
 y_q(t)=e_1,\quad y_c(t)=te_2,\quad y_d(t)=t^2e_1,\quad y_u(t)=y_v(t)=0.
\end{equation}
Then $\Phi_\rho(Y(t))=t^4$ and $\dist(Y(t),\Ys)$ is comparable to $|t|$. For $p\geq3$, choose an orthonormal triple with the same reference row $e_1$ and define $Y(t)$ by
\begin{equation}\label{eq:five-eighth-curve}
 y_q(t)=e_1,\quad y_u(t)=te_2,\quad y_v(t)=te_3,\quad
 y_c(t)=2t^2e_1,\quad y_d(t)=4t^4e_1.
\end{equation}
Again $g(Y(t))=0$, $\Phi_\rho(Y(t))=16t^8$, and $\dist(Y(t),\Ys)$ is comparable to $|t|$. The degree-three bound in \cref{thm:general} supplies the matching eighth-order lower bound. Both exponents are therefore sharp.
\end{proof}

We next give a family of higher-order growth examples. 
\begin{proposition}[A family at every higher degree]\label[proposition]{ex:family}
For every integer $\ell\geq3$, there exists an $(\ell+2)\times(\ell+2)$ SDP with attained strong duality, a unique rank-one primal optimum, maximum optimal dual-slack rank one, and singularity degree $\ell$ such that, for every $\rho>0$, $\Phi_\rho$ has sharp local growth exponent $2^{\ell-1}$ at factor width $p=2$ and $2^\ell$ at every width $p\geq3$, at every optimal factor.
\end{proposition}
\begin{proof}
\noindent\textbf{Step 1. Construction and optimality.}
Consider the SDP with factor rows $y_1,\ldots,y_{\ell-1},y_u,y_v,y_q\in\R^p$, objective $\norm{y_1}^2$, and constraints
\begin{equation}\label{eq:family}
\begin{aligned}
 \norm{y_q}^2&=1,\qquad
 \norm{y_{j+1}}^2=\ip{y_j}{y_q}\quad(1\leq j\leq\ell-2),\\
 \norm{y_u}^2+\norm{y_v}^2&=\ip{y_{\ell-1}}{y_q},\qquad
 \norm{y_u}^2-\norm{y_v}^2=0,\\
 2\ip{y_u}{y_v}&=0,\qquad
 \ip{y_u}{y_q}=0,\qquad \ip{y_v}{y_q}=0.
\end{aligned}
\end{equation}
An argument similar to Step 1 of \cref{ex:five} gives the unique optimum $\bar X=\diag(0,\ldots,0,1)$. Indeed, starting from $y_1=0$ (from the objective) and $y_q\not =0$ (from $\norm{y_q}^2=1$), we have $y_j=0$, $j=2,\dots \ell -1$ by $\norm{y_{j+1}}^2=\ip{y_j}{y_q}$ and $y_u= y_v =0 $ from  $\norm{y_u}^2+\norm{y_v}^2= \ip{y_{\ell-1}}{y_q}$. The zero multiplier has slack $\diag(1,0,\ldots,0)$ and value zero, proving attained strong duality.

\noindent\textbf{Step 2. Dual-slack rank and singularity degree.}
Following Step 2 of the proof of \cref{ex:five}, the rank-one objective matrix is a maximum-rank slack and removes $e_1$. Once the first $j$ directions are removed, $\norm{y_{j+1}}^2=\ip{y_j}{y_q}$ becomes $\norm{y_{j+1}}^2=0$, removing $e_{j+1}$ ($1\leq j\leq\ell-2$). Finally, $\norm{y_u}^2+\norm{y_v}^2=\ip{y_{\ell-1}}{y_q}$ becomes $\norm{y_u}^2+\norm{y_v}^2=0$, removing $e_u,e_v$ together. The shortest chain is
\[
 \R^{\ell+2}\longrightarrow\Span\{e_2,\ldots,e_{\ell-1},e_u,e_v,e_q\}
 \longrightarrow\cdots\longrightarrow\Span\{e_u,e_v,e_q\}
 \longrightarrow\Span\{e_q\}.
\]
Here the $e$'s are coordinate vectors, and there are $\ell-1+1=\ell$ steps.

\noindent\textbf{Step 3. Growth bounds.}
For $p=2$, put $\delta=\sqrt{\Phi_\rho(Y)}$. Apply \eqref{eq:five-isotropy}--\eqref{eq:scalar-identity} in Step 3 of \cref{ex:five} to the equalities $\norm{y_u}^2-\norm{y_v}^2=0$, $2\ip{y_u}{y_v}=0$, $\ip{y_u}{y_q}=0$, and $\ip{y_v}{y_q}=0$. This gives $\norm{y_u}+\norm{y_v}\leq C\delta^{1/2}$. Starting with $\norm{y_1}\leq\delta$, the chain equalities $\norm{y_{j+1}}^2=\ip{y_j}{y_q}$ give $\norm{y_{j+1}}^2\leq C(\norm{y_j}+\delta)$, and hence
\begin{equation}\label{eq:family-recursion}
 \norm{y_j}\leq C_j\delta^{1/2^{j-1}},\qquad 1\leq j\leq\ell-1.
\end{equation}
Set $\widehat y_q=y_q/\norm{y_q}$ and all other rows of $\widehat Y$ to zero. Then $\widehat Y\in\Ys$, and \eqref{eq:family-recursion}, the $y_u,y_v$ bound and $|\norm{y_q}-1|\leq C\delta$ give
\[
 \dist(Y,\Ys)
 \leq\sum_{j=1}^{\ell-1}\norm{y_j}+\norm{y_u}+\norm{y_v}+|\norm{y_q}-1|
 \leq C\delta^{1/2^{\ell-2}}=C\Phi_\rho(Y)^{1/2^{\ell-1}}.
\]
For $p\geq3$, \cref{thm:general} gives the lower bound with exponent $2^\ell$.

\noindent\textbf{Step 4. Sharpness.}
Choose orthonormal $e_1,e_2\in\R^p$ with $e_1$ the reference optimal $y_q$ row. For both curves $Y(t)$, fix $y_q(t)=e_1$ and recursively set $y_j(t)=\norm{y_{j+1}(t)}^2e_1$ for $j=\ell-2,\ldots,1$. For $p=2$, take $y_u(t)=y_v(t)=0$, $y_{\ell-1}(t)=te_2$; then $\Phi_\rho(Y(t))=t^{2^{\ell-1}}$. For $p\geq3$, extend to an orthonormal triple and take $y_u(t)=te_2$, $y_v(t)=te_3$, $y_{\ell-1}(t)=2t^2e_1$; then $\Phi_\rho(Y(t))=2^{2^{\ell-1}}t^{2^\ell}$. Both curves are feasible and have distance to $\Ys$ of order $|t|$, proving sharpness.
\end{proof}

\section{Conclusion}\label{sec:conclusion}
In this paper, we show that at a maximum-rank optimal factor, strict complementarity characterizes quadratic growth of the function $\Phi_\rho$ under overparameterization, without assuming a smooth feasible manifold or primal uniqueness. We further relate higher-order growth of $\Phi_\rho$ to the singularity degree $d$: the function $\Phi_\rho$ has a local $2^d$-power growth bound for $d\geq1$. Degree two yields sharp quartic growth; the converse holds when factor width is larger or equal to the threshold $\max\{r+1,\dim \ker Z^\star-1\}$. Under LICQ, the quadratic and quartic characterizations also apply to the objective on feasible factors. Higher-degree examples show that factor width affects both the sharp exponent and the sharpness of the threshold.

%\clearpage
\bibliographystyle{siamplain}
\bibliography{references}
\end{document}